\documentclass[11pt]{article}

\usepackage{iftex}
\ifXeTeX
  
\fi
\usepackage{amsmath,amssymb,amsthm,accents,comment}
\usepackage{indentfirst,cite}
\usepackage[a4paper,margin=1in]{geometry}
\usepackage{graphicx,booktabs,subcaption,placeins,needspace}
\usepackage{xcolor,url}
\usepackage[colorlinks=true,allcolors=blue]{hyperref}
\graphicspath{{figs/}}
\newif\ifshowfigures
\showfigurestrue
\newcommand{\papergraphic}[2]{%
  \ifshowfigures\includegraphics[width=#1]{#2}%
  \else\resizebox{#1}{!}{\phantom{\rule{100pt}{70pt}}}%
  \fi}
\newcommand{\panel}[2]{\begin{subfigure}[t]{.48\linewidth}\centering
  \papergraphic{\linewidth}{#1}\caption{#2}\end{subfigure}}
\numberwithin{figure}{section}
\numberwithin{table}{section}
\allowdisplaybreaks[4]
\newcommand{\compactmathspacing}{\thinmuskip=2mu \medmuskip=2.5mu \thickmuskip=3mu\relax}
\AddToHook{cmd/small/after}{%
  \setlength{\abovedisplayskip}{6pt plus 1pt minus 1pt}%
  \setlength{\belowdisplayskip}{6pt plus 1pt minus 1pt}%
  \setlength{\abovedisplayshortskip}{0pt plus 1pt}%
  \setlength{\belowdisplayshortskip}{4pt plus 1pt minus 1pt}%
}
\numberwithin{equation}{section}
\newtheorem{theorem}{Theorem}[section]
\newtheorem{lemma}{Lemma}[section]
\newtheorem{proposition}{Proposition}[section]

\newtheorem{assumption}{Assumption}[section]

\newtheorem{remark}{Remark}[section]

\newcommand{\headers}[2]{\markboth{#2}{#1}}
\DeclareRobustCommand{\email}[1]{\href{mailto:#1}{\nolinkurl{#1}}}
\newenvironment{keywords}{\par\addvspace{8pt}\noindent\textbf{Keywords:} }{\par}
\newenvironment{MSCcodes}{\par\addvspace{6pt}\noindent\textbf{AMS Subject Classification:} }{\par\addvspace{10pt}}
\newcommand{\E}{\mathbb E}
\newcommand{\F}{\mathcal F}
\newcommand{\TV}{\operatorname{TV}}
\newcommand{\dbtilde}[1]{\accentset{\approx}{#1}}
\newcommand{\dd}{\,\mathrm d}
\newcommand{\norm}[1]{\left\|#1\right\|}

\title{A total variation limiter for stochastic conservation laws with DG spatial discretization and SSPRK3--Milstein 
time stepping}
\headers{An STV Limiter for Stochastic Conservation Laws}{{Yunzhang Li, Chi-Wang Shu, and Weiran Xiong}}
\author{
Yunzhang Li\thanks{Research Institute of Intelligent Complex Systems,
Fudan University, Shanghai 200433, China
(\email{li_yunzhang@fudan.edu.cn}, \email{wrxiong26@m.fudan.edu.cn}).}
\and
Chi-Wang Shu\thanks{Division of Applied Mathematics,
Brown University, Providence, RI 02912, USA
(\email{chi-wang_shu@brown.edu}).}
\and
Weiran Xiong\footnotemark[1]
}
\date{}

\begin{document}
\maketitle

\begin{abstract}
Motivated by the challenge of preserving high-order accuracy while suppressing the oscillations reported in [\textit{SIAM J. Sci. Comput.}, 42 (2020), pp. A54--A86], we propose a new limiter for discontinuous Galerkin (DG) methods solving stochastic conservation laws driven by nonlinear multiplicative noise.
A counterexample shows that classical endpoint limiting alone is insufficient to control the nonlinear noise contribution.
To address this difficulty, we introduce a new scaling of the higher-order polynomial remainder.
Our time stepping combines a third-order strong stability preserving Runge--Kutta method with the Milstein scheme to improve both stability and temporal accuracy.
Extending the classical total variation analysis in [\textit{Math. Comp.}, 52 (1989), pp. 411--435] to the stochastic setting, we establish estimates of stochastic total variation for the fully discrete DG scheme and prove that the exponentially weighted total variation of the cell averages is a supermartingale.
The analysis provides a new strategy for estimating nonlinear noise terms, with potential applications to numerical methods for other stochastic equations.
We also prove that the limiter preserves local high-order accuracy in smooth, strictly monotone regions.
Numerical experiments demonstrate that the limiter effectively suppresses spurious oscillations while maintaining high resolution near discontinuities.
\end{abstract}



\section{Introduction}\label{sec:introduction}

Conservation laws play a fundamental role in continuum mechanics, describing the evolution of conserved quantities such as mass, momentum, and energy.
In many physical and engineering systems, random perturbations arise from uncertain external forcing and unresolved fluctuations.
Such effects have motivated the study of stochastic partial differential equations, including the stochastic Navier--Stokes equations (see, e.g.,~\cite{MR2050201}) and stochastic Euler equations (see, e.g.,~\cite{MR1722278,MR3161482}) in fluid dynamics.
In particular, stochastic scalar conservation laws with multiplicative noise provide an important class of nonlinear hyperbolic models for studying transport phenomena under random perturbations (see, e.g.,~\cite{MR2419964,MR2652180}).
As in the deterministic case, solutions may develop discontinuities even from smooth initial data.
The accurate numerical approximation of such solutions remains challenging, as high-order schemes may exhibit spurious oscillations near discontinuities, while stochastic forcing introduces additional difficulties in stability analysis.

In this paper, we consider the following nonlinear stochastic hyperbolic scalar conservation law with a periodic boundary condition and a multiplicative stochastic perturbation
\begin{small}
\begin{equation}\label{eq:model}
\compactmathspacing\renewcommand{\quad}{\;}
\begin{cases}
\dd u(\omega,t,x)+\partial_x \left[f(u)\right](\omega,t,x)\dd t=g(\omega,t,u(\omega,t,x))\dd W_t, \,\,\,&(\omega,t,x)\in\Omega\times(0,T]\times[0,\ell],\\
u(\omega,0,x)=u_0(\omega,x),
    &(\omega,x)\in\Omega\times[0,\ell],
\end{cases}
\end{equation}
\end{small}
where $T>0$ is the terminal time, $\ell>0$ is the spatial period, $u_0$ is the initial condition, $f$ is the physical flux, and $g$ is the noise coefficient. 
Here $\{W_t\}_{0\le t\le T}$ is a standard one-dimensional Brownian motion on a filtered probability space $(\Omega,\F,\{\F_t\}_{0\le t\le T},\mathbb P)$ satisfying the usual conditions.  
The well-posedness of stochastic scalar conservation laws with multiplicative noise has been studied in a number of works. 
Feng and Nualart~\cite{MR2419964} introduced an entropy solution framework and established existence results in the one-dimensional case. 
Subsequent studies addressed multidimensional problems and more general initial-boundary conditions; see, e.g.,~\cite{MR2917120,MR2652180,MR3021756,MR3150169}.
The purpose of this paper is to design and analyze a limiter for discontinuous Galerkin (DG) methods for~\eqref{eq:model} and to establish total variation estimates for the cell averages.

Numerical methods for stochastic conservation laws with multiplicative noise have been investigated in several works. 
Kr\"oker and Rohde~\cite{MR2899255} studied finite volume schemes for hyperbolic balance laws with multiplicative noise. 
Bauzet, Charrier, and Gallou\"et~\cite{MR3522970,MR3475838} established convergence results for flux-splitting and more general monotone finite volume schemes. 
Their subsequent work extended the analysis to bounded domains with Dirichlet boundary conditions~\cite{MR3601008}. 
Time-splitting methods were investigated by Bauzet~\cite{MR3207617} and Karlsen and Storr{\o}sten~\cite{MR3800013}, with the latter deriving an $L^1$ error estimate under spatially homogeneous noise and suitable regularity assumptions. 
Li, Shu, and Tang~\cite{MR4048017} developed a DG method for stochastic conservation laws, establishing $L^2$ stability for semidiscrete approximations of fully nonlinear equations and error estimates for smooth solutions of semilinear equations with variable coefficients.

The DG method, based on discontinuous piecewise polynomial approximation spaces, was originally introduced by Reed and Hill~\cite{reed1973triangular} for neutron transport problems.
Cockburn et al. subsequently developed a series of Runge--Kutta discontinuous Galerkin (RKDG) methods for nonlinear hyperbolic conservation laws~\cite{MR983311,MR1015355,MR1010597,MR1103092,MR1619652}, combining DG spatial discretization with nonlinearly stable high-order Runge--Kutta time discretizations. 
The DG method offers several advantages, including high-order spatial accuracy, flexibility in mesh refinement and polynomial degree, and a compact computational structure that facilitates parallel implementation; see, e.g.,~\cite{MR2531713}. 
For deterministic conservation laws, the stability and accuracy of DG methods have been extensively studied.
Jiang and Shu~\cite{MR1223232} established a cell entropy inequality for semidiscrete DG methods with monotone numerical fluxes, yielding an $L^2$ stability estimate. 
Zhang and Shu~\cite{MR2084230} derived error estimates for fully discrete RKDG methods applied to scalar conservation laws with smooth solutions.

Although stability estimates and error bounds for smooth solutions have been established for DG methods, achieving nonoscillatory numerical approximations in the presence of discontinuities remains challenging. 
Nonlinear limiters are therefore widely used in high-order DG methods to control numerical oscillations. 
Classical total variation diminishing (TVD) limiters can effectively suppress oscillations but may reduce accuracy near smooth extrema. 
To overcome this difficulty, Shu~\cite{MR890256} introduced the total variation bounded (TVB) modification of the minmod function, allowing high-order accuracy to be retained near smooth extrema under suitable conditions. 
Cockburn and Shu~\cite{MR983311} subsequently developed a TVB limiter within the RKDG framework and established the total variation bounded in the means property for one-dimensional scalar conservation laws under an appropriate CFL condition.
For higher-order DG approximations, Biswas et al.~\cite{MR1273828} proposed an adaptive moment limiter that successively modifies polynomial coefficients from higher to lower degrees. 
Other approaches include weighted essentially nonoscillatory (WENO) and Hermite-WENO limiters, which employ reconstruction procedures in troubled cells to control numerical oscillations while preserving the cell averages~\cite{MR2022691,MR2126118,MR2125442}.
Further developments include troubled-cell indicators~\cite{MR2199917}, simple WENO limiters~\cite{MR2994306}, and extensions to unstructured meshes~\cite{MR3066149}.
Another important class consists of bound-preserving limiters, which enforce the maximum principle for scalar conservation laws or positivity constraints for compressible Euler equations while maintaining high-order accuracy under suitable conditions~\cite{MR2601091,MR2725380,MR2886318}.

As in the deterministic case, spurious oscillations near discontinuities were observed in the numerical experiments for stochastic conservation laws in~\cite{MR4048017}.
As pointed out in~\cite[Remark~4.1]{MR4048017}, $L^2$ stability alone is insufficient to control these oscillations, and nonlinear limiters are desirable.
However, extending the classical total variation estimates for deterministic DG methods to stochastic conservation laws introduces several new difficulties.
Even in the absence of transport, multiplicative noise can lead to an increase in the expected total variation of the numerical cell averages.
Moreover, a spatially dependent noise coefficient can generate nonzero total variation from constant initial data, highlighting the importance of assuming that the noise coefficient has no explicit spatial dependence.
A more fundamental difficulty arises from nonlinear multiplicative noise.
In the deterministic case, the evolution of the cell averages depends only on the numerical fluxes at cell interfaces, and the total variation analysis of Cockburn and Shu~\cite{MR983311} requires only the control of the endpoint deviations.
In the stochastic case, however, the nonlinear noise contribution depends on the entire DG polynomial within each cell.
As demonstrated by a counterexample in Section~\ref{sec:examples}, for polynomial degrees $k\ge3$, classical endpoint limiting alone is insufficient to establish such estimates in the presence of nonlinear multiplicative noise.

To address these difficulties and extend the classical total variation estimates of Cockburn and Shu~\cite{MR983311} to the stochastic setting, we design a stochastic total variation (STV) limiter for high-order DG methods.
The proposed limiter combines the classical minmod limiting of the endpoint deviations with a new scaling term for the higher-order polynomial remainder while preserving the cell averages.
Controlling the higher-order remainder is essential for establishing estimates of stochastic total variation in the presence of nonlinear multiplicative noise.
The resulting ordering property of neighboring limited polynomials provides a new approach to estimating nonlinear noise terms, with potential applications to numerical methods for other stochastic equations.
We apply the STV limiter at each stage of the third-order strong stability preserving (SSP) Runge--Kutta method for the deterministic part and again after the Milstein step for the stochastic part.
Under a suitable CFL condition, we establish a conditional expectation estimate for the total variation of the cell averages.
This estimate holds for any fixed polynomial degree $k\ge1$ and yields an exponential bound on the expected total variation.
Moreover, the exponentially weighted total variation is a nonnegative supermartingale.
We also prove that the proposed limiter remains inactive in smooth, strictly monotone regions under suitable assumptions, thereby preserving the local high-order accuracy in these regions.

The paper is organized as follows.
Section~\ref{sec:pre} introduces the notation and assumptions.
Section~\ref{sec:algorithm} presents the STV limiter and the fully discrete DG scheme.
Section~\ref{sec:STV} establishes estimates of stochastic total variation and investigates the local accuracy of the STV limiter.
We also extend the analysis to numerical quadrature and discuss the scope and limitations of the results.
Section~\ref{sec:numerical} presents numerical experiments to illustrate the performance of the proposed limiter.
Section~\ref{sec:conclusion} contains concluding remarks.

\section{Preliminaries}\label{sec:pre}

In this section, we introduce the notation, definitions, and assumptions used in the subsequent analysis.

Let $M$ be a positive integer. We divide the time interval $[0,T]$ into $M$ uniform subintervals with time step $\Delta t=T/M$. The time nodes are denoted by $t_n=n\Delta t$, $n=0,\ldots,M$.
For $n=0,\ldots,M-1$, let $\Delta W_n=W_{t_{n+1}}-W_{t_n}$ denote the Brownian increments.
The stochastic integral is understood in the It\^o sense. 
The dependence on $\omega\in\Omega$ will be omitted when no confusion arises. We denote expectation and conditional expectation by $\E$ and $\E[\,\cdot\mid\F_t]$, respectively. For $a,b,c\in\mathbb R$, the minmod function is defined by
\begin{small}
\begin{equation}\label{defminmod}
m(a,b,c)=
\begin{cases}
\min\{a,b,c\}, & a,b,c>0,\\
\max\{a,b,c\}, & a,b,c<0,\\
0, & \text{otherwise}.
\end{cases}
\end{equation}
\end{small}

For the spatial discretization, we partition $[0,\ell]$ into $N\ge2$ uniform cells $I_j=[x_{j-\frac12},x_{j+\frac12}]$, $j=1,\ldots,N$, with mesh size $\Delta x=\ell/N$, where $x_{j-\frac12}=(j-1)\Delta x$ and $x_{j+\frac12}=j\Delta x$.
The cell center is $x_j=(x_{j-\frac12}+x_{j+\frac12})/2$.

Let $k\ge1$ be a fixed polynomial degree, and let $P^k(I_j)$ denote the space of polynomials of degree at most $k$ on $I_j$. The piecewise-polynomial space is defined by
\begin{small}
\begin{equation*}
V_h^k=\{v_h\in L^2(0,\ell):v_h|_{I_j}\in P^k(I_j),\ j=1,\ldots,N\}.
\end{equation*}
\end{small}
The left and right traces at each interface $x_{j+\frac12}$ are denoted by $v_{h,j+\frac12}^-=\lim_{x\uparrow x_{j+\frac12}}v_h(x)$ and $v_{h,j+\frac12}^+=\lim_{x\downarrow x_{j+\frac12}}v_h(x)$, respectively.
All cell-indexed quantities are extended periodically in $j$, while the spatial nodes satisfy $x_{j+N}=x_j+\ell$.

For $v_h\in V_h^k$, we define the cell averages and their differences by
\begin{small}
\begin{equation*}
\overline v_j:=\frac{1}{\Delta x}\int_{I_j}v_h(x)\dd x,\qquad
\Delta\overline v_j:=\overline v_{j+1}-\overline v_j,\qquad
\overline v:=(\overline v_j)_{j=1}^N.
\end{equation*}
\end{small}
The total variation of the cell averages is defined as
\(
\TV(\overline v):=\sum_{j=1}^N|\Delta\overline v_j|.
\)
The same notation applies to the numerical solution $u_h^n$ and its cell averages $\overline u_j^n$. 
For brevity, we write $\sum_j$ for $\sum_{j=1}^N$ when the summation range is clear.

For the DG spatial discretization, we use a deterministic numerical flux $\widehat f:\mathbb R^2\to\mathbb R$ that is consistent with the physical flux $f$, nondecreasing in its first argument, and nonincreasing in its second argument. 
We further assume that $\widehat f$ is globally Lipschitz continuous with the Lipschitz constant $L>0$.

For $s\in[0,T]$, we denote the Borel $\sigma$-algebra on $[0,s]$ by $\mathcal B([0,s])$. We fix a jointly measurable version of $g$. For every $r\in\mathbb R$ and $s\in[0,T]$, the mapping $(\omega,t)\longmapsto g(\omega,t,r)$ on $\Omega\times[0,s]$ is $\F_s\otimes\mathcal B([0,s])$-measurable. 

We make the following assumptions throughout the analysis.

\begin{assumption}[Noise coefficient]\label{ass:noise}
For each $t\in[0,T]$, $g(t,\cdot)\in C^1(\mathbb R)$ almost surely.
Define $q(t,u)=g(t,u)\partial_u g(t,u)$.
There exist nonnegative constants $M_g$, $L_g$, and $L_q$ such that, for each $t\in[0,T]$, almost surely, for all $r_1,r_2\in\mathbb R$,
\begin{small}
\[
|g(t,0)|\le M_g,\quad
|g(t,r_1)-g(t,r_2)|\le L_g|r_1-r_2|,\quad
|q(t,r_1)-q(t,r_2)|\le L_q|r_1-r_2|.
\]
\end{small}
\end{assumption}

\begin{assumption}[Initial value]\label{ass:initial}
The initial condition $u_0$ is $\F_0$-measurable as an $L^2(0,\ell)$-valued random variable such that
\begin{small}
\begin{equation*}
\E\norm{u_0}_{L^2(0,\ell)}^2<\infty.
\end{equation*}
\end{small}
\end{assumption}

\begin{assumption}[CFL condition]\label{ass:CFL}
The spatial and temporal mesh sizes satisfy
\begin{small}
\begin{equation}\label{eq:CFL}
\lambda:=\frac{\Delta t}{\Delta x}\le\frac{1}{4L},
\end{equation}
\end{small}
where $L>0$ is the Lipschitz constant of the numerical flux $\widehat f$.
\end{assumption}

\section{The STV limiter and the fully discrete DG scheme}\label{sec:algorithm}

In this section, we introduce the STV limiter, establish its basic properties, and incorporate it into the fully discrete DG scheme.

\subsection{The STV limiter}
For any $u_h\in V_h^k$, the STV limiter defines a modified piecewise polynomial $u_h^{(\mathrm{mod})}\in V_h^k$ while preserving the cell averages.
The limiter consists of three steps: limiting the endpoint deviations, scaling the higher-order remainder, and constructing the limited polynomial.
For each cell $I_j$, these steps are summarized as follows:
\begin{small}
\[
u_h
\xrightarrow{\text{Step 1}}
(\overline u_j,\widetilde u_j^{(\mathrm{mod})},\dbtilde u_j^{(\mathrm{mod})})
\xrightarrow{\text{Step 2}}
(\overline u_j,\widetilde u_j^{(\mathrm{mod})},\dbtilde u_j^{(\mathrm{mod})},\theta_j r_j)
\xrightarrow{\text{Step 3}}
u_h^{(\mathrm{mod})}.
\]
\end{small}

\paragraph{Step 1}
Define the endpoint deviations on each cell $I_j$ by
\begin{small}
\begin{equation}\label{eq:offset}
\widetilde u_j=u_{h,j+\frac12}^{-}-\overline u_j,
\qquad
\dbtilde u_j=\overline u_j-u_{h,j-\frac12}^{+}.
\end{equation}
\end{small}
The endpoint deviations are then modified by
\begin{small}
\begin{equation}\label{eq:mm}
\widetilde u_j^{(\mathrm{mod})}
=m(\widetilde u_j,\Delta\overline u_j,\Delta\overline u_{j-1}), \qquad
\dbtilde u_j^{(\mathrm{mod})}
=m(\dbtilde u_j,\Delta\overline u_j,\Delta\overline u_{j-1}),
\end{equation}
\end{small}
where $m$ is the minmod function defined by~\eqref{defminmod}.

\paragraph{Step 2}
Using the original endpoint deviations in~\eqref{eq:offset}, we define the higher-order remainder for $x\in I_j$ by
\begin{small}
\begin{equation}\label{eq:r}
\begin{aligned}
r_j(x)={}&u_h(x)-\overline u_j
-(\widetilde u_j+\dbtilde u_j)\frac{x-x_j}{\Delta x}-(\widetilde u_j-\dbtilde u_j)
\left(\frac{3(x-x_j)^2}{(\Delta x)^2}-\frac14\right).
\end{aligned}
\end{equation}
\end{small}
We introduce a scaling factor $\theta_j$ for the higher-order remainder, defined by
\begin{small}
\begin{equation}\label{eq:theta}
\begin{gathered}
\theta_j:=
\begin{cases}
\displaystyle
\min\left\{
1,\frac{|\Delta\overline u_{j-1}|}{4B_j},
\frac{|\Delta\overline u_j|}{4B_j}
\right\}, & B_j>0,\\[2mm]
1, & B_j=0,
\end{cases}
\end{gathered}
\end{equation}
\end{small}
where
\begin{small}
\begin{equation}\label{defBj}
   B_j=\max_{x\in I_j}
\left|
\frac{r_j(x)}
{1-4(x-x_j)^2/(\Delta x)^2}
\right|. 
\end{equation}
\end{small}
We set $B_j=0$ for $k=1,2$. For $k\geq 3$, $B_j$ is also well defined; see Section~\ref{sec32}.

\paragraph{Step 3}
Using the modified endpoint deviations and the scaled remainder, we define the limited polynomial on each cell $I_j$ by
\begin{small}
\begin{equation}\label{eq:limiter}
u_h^{(\mathrm{mod})}(x)=\overline u_j
+\bigl(\widetilde u_j^{(\mathrm{mod})}
+\dbtilde u_j^{(\mathrm{mod})}\bigr)
\frac{x-x_j}{\Delta x}
+\bigl(\widetilde u_j^{(\mathrm{mod})}
-\dbtilde u_j^{(\mathrm{mod})}\bigr)
\left(\frac{3(x-x_j)^2}{(\Delta x)^2}-\frac14\right)
+\theta_jr_j(x).
\end{equation}
\end{small}

\subsection{Properties of the STV limiter}\label{sec32}
We next establish some basic properties of the STV limiter.
In view of~\eqref{eq:r}, we have
\begin{small}
\begin{equation}\label{eq:rzero}
\int_{I_j}r_j(x)\dd x=0,\qquad
r_j(x_{j-\frac12})=r_j(x_{j+\frac12})=0.
\end{equation}
\end{small}
It follows that $r_j\equiv0$ for $k=1,2$. For $k\ge3$, the two endpoint zeros imply that
\begin{small}
\[
 \frac{r_j(x)}{1-4(x-x_j)^2/(\Delta x)^2}\in P^{k-2}(I_j).
\]
\end{small}
Thus, $B_j$ in~\eqref{defBj} is well defined, and~\eqref{eq:theta} gives $0\le\theta_j\le1$.

For $k=1$, we have $\widetilde u_j=\dbtilde u_j$ and $r_j\equiv0$, so that the two modified endpoint deviations coincide and $u_h^{(\mathrm{mod})}|_{I_j}\in P^1(I_j)$.
For $k\ge2$, it follows directly from~\eqref{eq:limiter} that $u_h^{(\mathrm{mod})}|_{I_j}\in P^k(I_j)$.
Hence $u_h^{(\mathrm{mod})}\in V_h^k$ for all $k\ge1$.

By~\eqref{eq:rzero} and~\eqref{eq:limiter}, the cell averages and endpoint deviations satisfy
\begin{small}
\begin{equation}\label{eq:preserve}
\frac1{\Delta x}
\int_{I_j}u_h^{(\mathrm{mod})}(x)\dd x
=\overline u_j, \quad
(u_h^{(\mathrm{mod})})_{j+\frac12}^{-}-\overline u_j
=\widetilde u_j^{(\mathrm{mod})},\quad
\overline u_j-(u_h^{(\mathrm{mod})})_{j-\frac12}^{+}
=\dbtilde u_j^{(\mathrm{mod})}.
\end{equation}
\end{small}
Moreover, the remainder associated with $u_h^{(\mathrm{mod})}$ through~\eqref{eq:r} satisfies
\begin{small}
\begin{equation}\label{eq:rmod}
r_j^{(\mathrm{mod})}(x)=\theta_jr_j(x), \quad
|r_j^{(\mathrm{mod})}(x)|
\le\frac14
\min\{|\Delta\overline u_{j-1}|,|\Delta\overline u_j|\}
\left(1-\frac{4(x-x_j)^2}{(\Delta x)^2}\right).
\end{equation}
\end{small}

\subsection{The fully discrete DG scheme}

We now incorporate the STV limiter into the fully discrete DG scheme for~\eqref{eq:model}.
Let $\Pi_h$ denote the cellwise $L^2$ projection onto $V_h^k$ and $\Lambda_h$ the STV limiter defined by~\eqref{eq:limiter}.
We take $u_h^0=\Lambda_h(\Pi_h u_0)$.
For $u_h\in V_h^k$, we define the DG spatial discretization operator $L_h:V_h^k\to V_h^k$ by
\begin{small}
\[
\int_{I_j}L_h(u_h)v\dd x
=\int_{I_j}f(u_h)v_x\dd x
-\widehat f_{j+\frac12}(u_h)v(x_{j+\frac12})
+\widehat f_{j-\frac12}(u_h)v(x_{j-\frac12})
\]
\end{small}
for all $v\in P^k(I_j)$ and $j=1,\ldots,N$, where $\widehat f_{j+\frac12}(u_h)=\widehat f(u_{h,j+\frac12}^-,u_{h,j+\frac12}^+)$.

For the time discretization, we follow the idea in~\cite{MR3800013}, and
first apply the third-order SSP Runge--Kutta method~\cite{MR983311} to the deterministic part of~\eqref{eq:model} and 
then the Milstein scheme to the stochastic part.
For $n=0,\ldots,M-1$, given $u_h^n\in V_h^k$, we compute $u_h^{n+1}$ by
\begin{small}
\begin{equation}\label{eq:dg}
\begin{aligned}
u_h^{(1)}
&=\Lambda_h\left(u_h^n+\Delta t L_h(u_h^n)\right),\\
u_h^{(2)}
&=\Lambda_h\left(\frac34u_h^n+\frac14u_h^{(1)}
+\frac14\Delta t L_h(u_h^{(1)})\right),\\
u_h^{n,*}
&=\Lambda_h\left(\frac13u_h^n+\frac23u_h^{(2)}
+\frac23\Delta t L_h(u_h^{(2)})\right),\\
u_h^{n+1}
&=\Lambda_h\left(u_h^{n,*}
+\Delta W_n\Pi_h g(t_n,u_h^{n,*})
+\frac12\bigl[(\Delta W_n)^2-\Delta t\bigr]\Pi_h\mathcal H_h^n\right),
\end{aligned}
\end{equation}
\end{small}
where
\begin{small}
\begin{equation}\label{eq:milstein-correction}
\mathcal H_h^n=\partial_u g(t_n,u_h^{n,*})\Pi_h g(t_n,u_h^{n,*}).
\end{equation}
\end{small}

Taking cell averages in the last equation of~\eqref{eq:dg} and using~\eqref{eq:preserve}, we obtain
\begin{small}
\begin{equation}\label{eq:mean}
\overline u_j^{n+1}
=\overline u_j^{n,*}
+G_j^n\Delta W_n
+\frac12 H_j^n\bigl[(\Delta W_n)^2-\Delta t\bigr],
\end{equation}
\end{small}
where
\begin{small}
\[
G_j^n:=\frac1{\Delta x}\int_{I_j}g(t_n,u_h^{n,*}(x))\dd x,
\qquad
H_j^n:=\frac1{\Delta x}\int_{I_j}\mathcal H_h^n(x)\dd x.
\]
\end{small}
Note that, in general, $G_j^n\ne g(t_n,\overline u_j^{n,*})$.
Since $L_h$, $\Pi_h$, and $\Lambda_h$ are deterministic measurable maps, it follows by induction from~\eqref{eq:dg} and Assumptions~\ref{ass:noise} and~\ref{ass:initial} that $u_h^n$, $u_h^{n,*}$, $G_j^n$, and $H_j^n$ are $\F_{t_n}$-measurable.

\begin{remark}[Stability of time discretization]
For deterministic linear advection, the DG scheme without limiting is linearly unstable for any fixed positive CFL number when the forward Euler time discretization is used for $k\ge1$~\cite{MR983311,MR1873283}.
With the third-order SSP Runge--Kutta time discretization, the DG scheme is $L^2$-stable for any $k\ge1$ under a suitable CFL condition~\cite{MR2669400}.
We therefore use the third-order SSP Runge--Kutta method for the deterministic part of~\eqref{eq:model} to improve both stability and temporal accuracy.
In the stochastic setting, however, developing higher-order SSP Runge--Kutta methods remains challenging.
For the stochastic part, we use the Milstein scheme, which achieves strong order one for stochastic differential equations (SDEs).
Higher-order strong schemes for SDEs, such as the explicit derivative-free scheme of strong order two in~\cite[Appendix~A]{MR4048017}, would present no essential difficulty under stronger assumptions, but would involve complicated notation and a considerably longer proof.
\end{remark}

\section{Estimates of stochastic total variation}\label{sec:STV}

In this section, we establish estimates of stochastic total variation for the cell averages of the fully discrete DG solution obtained with the STV limiter.
We then show that the STV limiter preserves local high-order accuracy in smooth, strictly monotone regions under suitable assumptions.
The total variation estimates are further extended to the quadrature approximation of the stochastic terms.
Finally, we discuss the scope and limitations of the analysis through several counterexamples.

\subsection{Main results}

Let $\{u_h^n\}_{n=0}^M$ be generated by the fully discrete DG scheme~\eqref{eq:dg} for a fixed polynomial degree $k\ge1$.
We have the following main result.

\begin{theorem}\label{thm:main}
Suppose that Assumptions~\ref{ass:noise}--\ref{ass:CFL} are satisfied.
Then, for every $n=0,\ldots,M-1$, almost surely,
\begin{small}
\begin{equation}\label{eq:onestep}
\E\left[\TV(\overline u^{n+1})\mid\F_{t_n}\right]
\le (1+\beta\Delta t)\TV(\overline u^n),
\end{equation}
\end{small}
where $\beta:=(L_q+2L_g^2)/\sqrt{2}$.
In particular,
\begin{small}
\begin{equation}\label{eq:result}
\sup_{0\le n\le M}\E\TV(\overline u^n)
\le e^{\beta T}\E\TV(\overline u^0).
\end{equation}
\end{small}
\end{theorem}

\begin{remark}
It follows from~\eqref{eq:onestep} that
\begin{small}
\begin{equation*}
\E\left[e^{- \beta t_{n+1}}\TV(\overline u^{n+1})\,\middle|\,\F_{t_n}\right]
\le e^{- \beta t_n}\TV(\overline u^n).
\end{equation*}
\end{small}
Hence the sequence $\{e^{-\beta t_n}\TV(\overline u^n)\}_{n=0}^M$
is a nonnegative supermartingale with respect to the filtration
$\{\F_{t_n}\}_{n=0}^M$.
\end{remark}

\subsection{Auxiliary lemmas}\label{sec:estimates}

We need the following two lemmas to prove Theorem~\ref{thm:main}.
We first establish an ordering property of neighboring limited polynomials and use it to derive the noise estimates.

\begin{lemma}\label{lem:order}
Let $u_h\in V_h^k$ be obtained by applying the STV limiter. 
For $x\in I_j$, the values of $u_h$ at $x$ and $x+\Delta x$ are taken from cells $I_j$ and $I_{j+1}$, respectively.
Then, for $j=1,\ldots,N$ and $x\in I_j$, it holds that
\begin{small}
\begin{equation}\label{eq:sign}
\begin{cases}
u_h(x+\Delta x)-u_h(x)\ge0, \quad& \text{if }\Delta\overline u_j>0;\\
u_h(x+\Delta x)-u_h(x)\le0, & \text{if }\Delta\overline u_j<0;\\
u_h(x+\Delta x)-u_h(x)=0, & \text{if }\Delta\overline u_j=0.
\end{cases}
\end{equation}
\end{small}
Consequently, we have
\begin{small}
\begin{equation}\label{eq:order}
 \frac1{\Delta x}\int_{I_j}|u_h(x+\Delta x)-u_h(x)|\dd x
 =|\Delta\overline u_j|.
\end{equation}
\end{small}
Moreover, under Assumption~\ref{ass:noise}, the noise averages $G_j^n$ and $H_j^n$ in~\eqref{eq:mean} satisfy, almost surely,
\begin{small}
\begin{equation}\label{eq:noise}
|G_{j+1}^n-G_j^n|\le L_g|\Delta\overline u_j^{n,*}|,\qquad
|H_{j+1}^n-H_j^n|\le (L_q+2L_g^2)|\Delta\overline u_j^{n,*}|.
\end{equation}
\end{small}
\end{lemma}

\begin{proof}
Since $u_h$ has been limited by the STV limiter, it follows from~\eqref{eq:rmod} that its remainder $r_j$, defined by~\eqref{eq:r}, satisfies
\begin{small}
\begin{equation}\label{eq:limitedr}
|r_j(x)|\le\frac14\min\{|\Delta\overline u_{j-1}|,|\Delta\overline u_j|\}
\left(1-\frac{4(x-x_j)^2}{(\Delta x)^2}\right),
\qquad x\in I_j.
\end{equation}
\end{small}

For $x\in I_j$, the uniform grid gives $x+\Delta x-x_{j+1}=x-x_j$. 
Therefore,~\eqref{eq:r} implies
\begin{small}
\begin{equation}\label{eq:difference}
 \begin{aligned}
  u_h(x+\Delta x)-u_h(x)
  ={}&\Delta\overline u_j
  +(\widetilde u_{j+1}-\widetilde u_j)
       \left(\frac{x-x_j}{\Delta x}
             +\frac{3(x-x_j)^2}{(\Delta x)^2}-\frac14\right)\\
 &+(\dbtilde u_{j+1}-\dbtilde u_j)
       \left(\frac{x-x_j}{\Delta x}
             -\frac{3(x-x_j)^2}{(\Delta x)^2}+\frac14\right)
 +r_{j+1}(x+\Delta x)-r_j(x).
 \end{aligned}
\end{equation}
\end{small}
Since $|x-x_j|\le\Delta x/2$,
\begin{small}
\[
 \frac{2|x-x_j|}{\Delta x}\le\frac12+\frac{2(x-x_j)^2}{(\Delta x)^2},\qquad
 2\left|\frac{3(x-x_j)^2}{(\Delta x)^2}-\frac14\right|
 \le\frac12+\frac{2(x-x_j)^2}{(\Delta x)^2}.
\]
\end{small}
Using $|a+b|+|a-b|=2\max\{|a|,|b|\}$ for real $a,b$, we obtain
\begin{small}
\begin{equation}\label{eq:shape}
 \begin{aligned}
 &\left|\frac{x-x_j}{\Delta x}+\frac{3(x-x_j)^2}{(\Delta x)^2}-\frac14\right|
 +\left|\frac{x-x_j}{\Delta x}-\frac{3(x-x_j)^2}{(\Delta x)^2}+\frac14\right|\\
 =&2\max\left\{\frac{|x-x_j|}{\Delta x},
     \left|\frac{3(x-x_j)^2}{(\Delta x)^2}-\frac14\right|\right\}
 \le\frac12+\frac{2(x-x_j)^2}{(\Delta x)^2}.
 \end{aligned}
\end{equation}
\end{small}

Since the two neighboring cells share the same minmod argument $\Delta\overline u_j$ in~\eqref{eq:mm}, it follows from~\eqref{eq:preserve} that
\begin{small}
\begin{equation}\label{eq:offsetbound}
\max\left\{
|\widetilde u_{j+1}-\widetilde u_j|,
|\dbtilde u_{j+1}-\dbtilde u_j|
\right\}
\le|\Delta\overline u_j|.
\end{equation}
\end{small}
Moreover,~\eqref{eq:limitedr} gives
\begin{small}
\[
|r_{j+1}(x+\Delta x)-r_j(x)|
\le\frac{|\Delta\overline u_j|}{2}
\left(1-\frac{4(x-x_j)^2}{(\Delta x)^2}\right).
\]
\end{small}
Combining these bounds with~\eqref{eq:difference}
and~\eqref{eq:shape}, we obtain
\begin{small}
\[
\compactmathspacing
\begin{aligned}
|u_h(x+\Delta x)-u_h(x)-\Delta\overline u_j|
\le|\Delta\overline u_j|
\left(\frac12+\frac{2(x-x_j)^2}{(\Delta x)^2}\right)
+\frac{|\Delta\overline u_j|}{2}
\left(1-\frac{4(x-x_j)^2}{(\Delta x)^2}\right)=|\Delta\overline u_j|.
\end{aligned}
\]
\end{small}
This proves~\eqref{eq:sign}.
Since $u_h(x+\Delta x)-u_h(x)$ does not change sign on $I_j$, we have
\begin{small}
\[
 \compactmathspacing
 \begin{aligned}
 \frac1{\Delta x}\int_{I_j}|u_h(x+\Delta x)-u_h(x)|\dd x
 &=\left|\frac1{\Delta x}\int_{I_j}(u_h(x+\Delta x)-u_h(x))\dd x\right|=|\overline u_{j+1}-\overline u_j|,
 \end{aligned}
\]
\end{small}
which is~\eqref{eq:order}.

By~\eqref{eq:dg}, $u_h^{n,*}$ satisfies~\eqref{eq:order}.
Since $g$ has no explicit spatial dependence, a change of variables and Assumption~\ref{ass:noise} give
\begin{small}
\[
 \begin{aligned}
 |G_{j+1}^n-G_j^n|
 &=\left|\frac1{\Delta x}\int_{I_j}
  \bigl[g(t_n,u_h^{n,*}(x+\Delta x))-g(t_n,u_h^{n,*}(x))\bigr]\dd x\right|\\
 &\le\frac{L_g}{\Delta x}\int_{I_j}|u_h^{n,*}(x+\Delta x)-u_h^{n,*}(x)|\dd x=L_g|\Delta\overline u_j^{n,*}|.
 \end{aligned}
\]
\end{small}

We next prove the second inequality in~\eqref{eq:noise}.
For $i=j,j+1$, the minmod bounds give
$|\widetilde u_i^{n,*}|,|\dbtilde u_i^{n,*}|\le|\Delta\overline u_j^{n,*}|$.
Combining these bounds with~\eqref{eq:r}, \eqref{eq:limitedr},
and~\eqref{eq:shape}, we obtain, for $x\in I_i$,
\begin{small}
\[
|u_h^{n,*}(x)-\overline u_i^{n,*}|
\le|\Delta\overline u_j^{n,*}|
\left(\frac12+\frac{2(x-x_i)^2}{(\Delta x)^2}\right)
+\frac{|\Delta\overline u_j^{n,*}|}{4}
\left(1-\frac{4(x-x_i)^2}{(\Delta x)^2}\right)
\le|\Delta\overline u_j^{n,*}|.
\]
\end{small}
Consequently,
\begin{small}
\begin{equation}\label{eq:cell-oscillation}
\norm{u_h^{n,*}-\overline u_i^{n,*}}_{L^\infty(I_i)}
\le|\Delta\overline u_j^{n,*}|,
\qquad i=j,j+1.
\end{equation}
\end{small}

By the definition of $H_i^n$ and~\eqref{eq:milstein-correction},
we have
\begin{small}
\[
H_i^n-\frac1{\Delta x}\int_{I_i}q(t_n,u_h^{n,*})\dd x
=\frac1{\Delta x}\int_{I_i}
\partial_u g(t_n,u_h^{n,*})
\left[\Pi_h g(t_n,u_h^{n,*})-g(t_n,u_h^{n,*})\right]\dd x.
\]
\end{small}
Since $|\partial_u g|\le L_g$ by Assumption~\ref{ass:noise},
the Cauchy--Schwarz inequality, the best approximation property
of the cellwise $L^2$ projection, and~\eqref{eq:cell-oscillation} yield
\begin{small}
\[
\begin{aligned}
\left|H_i^n-\frac1{\Delta x}\int_{I_i}q(t_n,u_h^{n,*})\dd x\right|
&\le\frac{L_g}{\sqrt{\Delta x}}
\norm{\Pi_h g(t_n,u_h^{n,*})-g(t_n,u_h^{n,*})}_{L^2(I_i)}\\
&\le\frac{L_g}{\sqrt{\Delta x}}
\norm{g(t_n,u_h^{n,*})-g(t_n,\overline u_i^{n,*})}_{L^2(I_i)}
\le L_g^2|\Delta\overline u_j^{n,*}|,
\qquad i=j,j+1.
\end{aligned}
\]
\end{small}
Moreover, by Assumption~\ref{ass:noise} and~\eqref{eq:order},
\begin{small}
\[
\left|\frac1{\Delta x}\int_{I_{j+1}}q(t_n,u_h^{n,*})\dd x
-\frac1{\Delta x}\int_{I_j}q(t_n,u_h^{n,*})\dd x\right|
\le\frac{L_q}{\Delta x}
\int_{I_j}|u_h^{n,*}(x+\Delta x)-u_h^{n,*}(x)|\dd x
=L_q|\Delta\overline u_j^{n,*}|.
\]
\end{small}
Combining the preceding two estimates gives the second inequality in~\eqref{eq:noise}.
\end{proof}

We next show that the Runge--Kutta method in~\eqref{eq:dg} does not increase the total variation of the cell averages.

\begin{lemma}\label{lem:flux}
Under Assumption~\ref{ass:CFL}, we have
\begin{small}
\begin{equation}\label{eq:rk-tvd}
\TV(\overline u^{n,*})\le\TV(\overline u^n),\qquad n=0,\ldots,M-1.
\end{equation}
\end{small}
\end{lemma}

\begin{proof}
Following Cockburn and Shu~\cite{MR983311,MR1873283}, we first consider a forward Euler step.
Let $u_h\in V_h^k$ be obtained by applying the STV limiter and set $w_h=u_h+\Delta t L_h(u_h)$.
By~\eqref{eq:rzero} and~\eqref{eq:preserve}, the scaling of the higher-order remainder leaves the cell averages and the limited endpoint values unchanged.
Set $F_j=\widehat f(\overline u_j+\widetilde u_j,\overline u_j-\dbtilde u_j)$.
For $\Delta\overline u_j\ne0$, define
\begin{small}
\[
C_{j+\frac12}=\lambda\frac{F_j-\widehat f_{j+\frac12}(u_h)}{\Delta\overline u_j},
\qquad
D_{j+\frac12}=\lambda\frac{F_{j+1}-\widehat f_{j+\frac12}(u_h)}{\Delta\overline u_j}.
\]
\end{small}
By the monotonicity and Lipschitz continuity of $\widehat f$ and~\eqref{eq:offsetbound}, we have
\begin{small}
\[
0\le C_{j+\frac12}
\le\lambda L\left(1-\frac{\dbtilde u_{j+1}-\dbtilde u_j}{\Delta\overline u_j}\right)\le2\lambda L,
\qquad 0\le D_{j+\frac12}
\le\lambda L\left(1+\frac{\widetilde u_{j+1}-\widetilde u_j}{\Delta\overline u_j}\right)\le2\lambda L.
\]
\end{small}
If $\Delta\overline u_j=0$, then $F_j=F_{j+1}=\widehat f_{j+\frac12}(u_h)$ by~\eqref{eq:offsetbound}, and we set $C_{j+\frac12}=D_{j+\frac12}=0$.

Taking cell averages in $w_h=u_h+\Delta t L_h(u_h)$, we obtain
\begin{small}
\[
\overline w_j
=\overline u_j-\lambda\bigl(\widehat f_{j+\frac12}(u_h)-\widehat f_{j-\frac12}(u_h)\bigr)
=\overline u_j+C_{j+\frac12}\Delta\overline u_j-D_{j-\frac12}\Delta\overline u_{j-1}.
\]
\end{small}
Since $C_{j+\frac12}+D_{j+\frac12}\le4\lambda L\le1$ by~\eqref{eq:CFL}, Harten's lemma~\cite[Proposition~2.1]{MR1873283} gives $\TV(\overline w)\le\TV(\overline u)$.

The above estimate applies to $u_h^n$, $u_h^{(1)}$ and $u_h^{(2)}$, since each has been limited by the STV limiter.
Using~\eqref{eq:preserve} and the convexity of $\TV$ in the first three equations of~\eqref{eq:dg}, we obtain
\begin{small}
\[
\begin{aligned}
\TV(\overline u^{(1)})
&\le\TV(\overline u^n),\\
\TV(\overline u^{(2)})
&\le\frac34\TV(\overline u^n)+\frac14\TV(\overline u^{(1)})
\le\TV(\overline u^n),\\
\TV(\overline u^{n,*})
&\le\frac13\TV(\overline u^n)+\frac23\TV(\overline u^{(2)})
\le\TV(\overline u^n).
\end{aligned}
\]
\end{small}
This proves~\eqref{eq:rk-tvd}.
\end{proof}

\subsection{Proof of the main theorem}\label{sec:mainproof}

We now combine the estimates in Lemmas~\ref{lem:order} and~\ref{lem:flux} to prove Theorem~\ref{thm:main}.

\begin{proof}
We first show by induction that $\TV(\overline u^n)$ is square integrable for $n=0,\ldots,M$.
Since $u_h^0=\Lambda_h(\Pi_h u_0)$ and both $\Pi_h$ and $\Lambda_h$ preserve cell averages, we have
\begin{small}
\[
\TV(\overline u^0)
\le2\sum_j|\overline u_j^0|
\le\frac2{\Delta x}\int_0^\ell|u_0(x)|\dd x
\le\frac{2\sqrt{\ell}}{\Delta x}\norm{u_0}_{L^2(0,\ell)}.
\]
\end{small}
It follows from Assumption~\ref{ass:initial} that $\E[\TV(\overline u^0)^2]<\infty$.

Suppose that $\E[\TV(\overline u^n)^2]<\infty$ for some $0\le n<M$.
By Lemma~\ref{lem:flux}, we have
\begin{small}
\[
|\Delta\overline u_j^{n,*}|
\le\TV(\overline u^{n,*})\le\TV(\overline u^n).
\]
\end{small}
Hence $\Delta\overline u_j^{n,*}$ is square integrable, and so are $G_{j+1}^n-G_j^n$ and $H_{j+1}^n-H_j^n$ by~\eqref{eq:noise}.

Taking the forward difference of~\eqref{eq:mean}, we obtain
\begin{small}
\begin{equation}\label{eq:milstein-jump}
\Delta\overline u_j^{n+1}
=\Delta\overline u_j^{n,*}
+(G_{j+1}^n-G_j^n)\Delta W_n
+\frac12(H_{j+1}^n-H_j^n)\bigl[(\Delta W_n)^2-\Delta t\bigr].
\end{equation}
\end{small}
Since $\Delta W_n\sim\mathcal N(0,\Delta t)$ is independent of $\F_{t_n}$, we have
\begin{small}
\[
\begin{gathered}
\E[(\Delta W_n)^2-\Delta t\mid\F_{t_n}]=0,\qquad
\E\!\left[\Delta W_n\bigl((\Delta W_n)^2-\Delta t\bigr)\mid\F_{t_n}\right]=0,\\
\E\!\left[\bigl((\Delta W_n)^2-\Delta t\bigr)^2\mid\F_{t_n}\right]
=\E[(\Delta W_n)^4\mid\F_{t_n}]-(\Delta t)^2
=2(\Delta t)^2.
\end{gathered}
\]
\end{small}
Recall that $u_h^{n,*}$, $G_j^n$ and $H_j^n$ are $\F_{t_n}$-measurable.
Thus, upon squaring~\eqref{eq:milstein-jump} and taking conditional expectations with respect to $\F_{t_n}$, all cross terms vanish and we obtain
\begin{small}
\[
\E\!\left[|\Delta\overline u_j^{n+1}|^2\mid\F_{t_n}\right]
=|\Delta\overline u_j^{n,*}|^2
+\Delta t\,|G_{j+1}^n-G_j^n|^2
+\frac{(\Delta t)^2}{2}|H_{j+1}^n-H_j^n|^2.
\]
\end{small}
Using the two estimates in~\eqref{eq:noise}, we obtain
\begin{small}
\begin{equation}\label{eq:jump-moment}
\E\!\left[|\Delta\overline u_j^{n+1}|^2\mid\F_{t_n}\right]
\le\left(1+L_g^2\Delta t+\frac{(L_q+2L_g^2)^2}{2}(\Delta t)^2\right)
|\Delta\overline u_j^{n,*}|^2
\le(1+\beta\Delta t)^2|\Delta\overline u_j^{n,*}|^2,
\end{equation}
\end{small}
where we have used $\beta=(L_q+2L_g^2)/\sqrt{2}$ and $L_g^2\le2\beta$.
Taking expectations in~\eqref{eq:jump-moment}, we see that each $\Delta\overline u_j^{n+1}$ is square integrable.
Since $\TV(\overline u^{n+1})$ is a finite sum of their absolute values, it is also square integrable.
This completes the induction.

We now prove~\eqref{eq:onestep}.
By the conditional Cauchy--Schwarz inequality and~\eqref{eq:jump-moment}, we have
\begin{small}
\[
\E\!\left[|\Delta\overline u_j^{n+1}|\mid\F_{t_n}\right]
\le\left(\E\!\left[|\Delta\overline u_j^{n+1}|^2\mid\F_{t_n}\right]\right)^{1/2}
\le(1+\beta\Delta t)|\Delta\overline u_j^{n,*}|.
\]
\end{small}
Summing over $j$ and using~\eqref{eq:rk-tvd}, we obtain
\begin{small}
\[
\E\!\left[\TV(\overline u^{n+1})\mid\F_{t_n}\right]
\le(1+\beta\Delta t)\TV(\overline u^{n,*})
\le(1+\beta\Delta t)\TV(\overline u^n),
\]
\end{small}
which proves~\eqref{eq:onestep}.
Taking expectations and iterating, we obtain
\begin{small}
\[
\E\TV(\overline u^n)
\le(1+\beta\Delta t)^n\E\TV(\overline u^0)
\le e^{\beta t_n}\E\TV(\overline u^0),
\]
\end{small}
which gives~\eqref{eq:result} since $t_n\le T$.
\end{proof}

\subsection{Preserving local accuracy of the STV limiter}
We next examine the effect of the STV limiter on the spatial approximation accuracy.
The following proposition gives sufficient conditions under which the limiter leaves the DG polynomial unchanged on a given cell.

\begin{proposition}\label{prop:accuracy}
Let $k\ge1$ be fixed and $u_h\in V_h^k$.
Let $u\in C^3(J)$, where $J\subset\mathbb R$ is an interval containing $I_{j-1}\cup I_j\cup I_{j+1}$.
Suppose that there exist positive constants $c_0$, $M_u$, and $C_{\mathrm{app}}$, independent of the grid, such that
\begin{small}
\begin{equation}\label{eq:smoothassumptions}
\inf_{x\in J}|u'(x)|\ge c_0,\qquad
\max_{0\le m\le3}\sup_{x\in J}|u^{(m)}(x)|\le M_u,
\qquad\max_{i=j-1,j,j+1}\norm{u_h-u}_{L^\infty(I_i)}
\le C_{\mathrm{app}}(\Delta x)^{k+1}.
\end{equation}
\end{small}
Then, for sufficiently small $\Delta x$, it holds that
\begin{small}
\begin{equation}\label{eq:inactive}
u_h^{(\mathrm{mod})}(x)=u_h(x),\qquad x\in I_j.
\end{equation}
\end{small}
\end{proposition}

The proof is given in Appendix~\ref{app:accuracy}.
This result shows that the STV limiter preserves the local approximation accuracy in smooth, strictly monotone regions.
Thus, the additional control of the higher-order remainder required for the stochastic total variation estimates does not compromise the local high-order accuracy.
For random inputs, the result holds pathwise whenever~\eqref{eq:smoothassumptions} is satisfied.

\begin{remark}[Accuracy at smooth extrema]
For $k=1,2$, since $r_j\equiv0$, the STV limiter reduces to the classical TVD limiter in~\cite{MR983311}.
Although Theorem~\ref{thm:main} also applies to the TVD limiter for $k=1,2$, the accuracy can degenerate at smooth extrema, as in the deterministic case.
The classical TVB limiter~\cite{MR890256,MR983311} can be applied pathwise to retain high-order accuracy at smooth extrema, with the parameter $M_{\rm TVB}(\omega)$ being a random variable that depends on the sample path of $|u_{xx}(\omega)|$, but its accuracy cannot be analyzed uniformly in $\omega$.
Moreover, when the TVB modification of $m$ is used in~\eqref{eq:mm}, one can have $\widetilde u_j^{(\mathrm{mod})}\ne\widetilde u_{j+1}^{(\mathrm{mod})}$ even when $\Delta\overline u_j=0$.
Consequently, the bound~\eqref{eq:offsetbound} and the ordering property~\eqref{eq:sign} are no longer guaranteed, and the two noise estimates in~\eqref{eq:noise} can fail.
Thus, Theorem~\ref{thm:main} does not hold for the classical TVB limiter, and establishing a stochastic analogue of the classical TVBM estimate requires a different analysis.

For $k\ge3$, directly incorporating the classical TVB modification into the STV limiter is insufficient to retain high-order accuracy at smooth extrema.
To see this, we note that the higher-order remainder $r_j$ in~\eqref{eq:r} is defined using the original endpoint deviations.
Therefore, replacing $m$ in~\eqref{eq:mm} by its TVB modification leaves both $B_j$ and $\theta_j$ unchanged.
Near a smooth extremum, two neighboring cell averages can be equal, so that $\Delta\overline u_j=0$.
If $r_j\not\equiv0$, then $B_j>0$ by~\eqref{defBj}, and hence $\theta_j=0$ by~\eqref{eq:theta}.
If $r_j\equiv0$, then $B_j=0$ and $\theta_j=1$.
In either case, $\theta_jr_j\equiv0$, and hence the reconstruction~\eqref{eq:limiter} is at most quadratic and cannot in general retain the full order of accuracy $k+1$ at smooth extrema.
\end{remark}

\subsection{Quadrature approximation}\label{sec:quadrature}

Theorem~\ref{thm:main} is established with exact evaluation of the spatial integrals in the stochastic terms.
In practical computations, these integrals are generally approximated by numerical quadrature.
We next show that the estimates in Theorem~\ref{thm:main} remain valid under suitable conditions on the quadrature rule.

Let $Q\ge1$, and let $x_{j,\nu}\in I_j$ and $w_\nu$, for $\nu=1,\ldots,Q$, denote deterministic quadrature nodes and weights satisfying
\begin{small}
\begin{equation}\label{eq:quadrature}
\compactmathspacing
x_{j+1,\nu}=x_{j,\nu}+\Delta x,\quad
w_\nu\ge0,\quad \sum_{\nu=1}^Qw_\nu=1,
\quad\sum_{\nu=1}^Qw_\nu p(x_{j,\nu})
=\frac1{\Delta x}\int_{I_j}p(x)\dd x,
\quad p\in P^{2k}(I_j).
\end{equation}
\end{small}
On each cell $I_j$, we define the quadrature approximation $\Pi_h^Q:C(I_j)\to P^k(I_j)$ of the $L^2$ projection by
\begin{small}
\[
\frac1{\Delta x}\int_{I_j}(\Pi_h^Q \phi)v\dd x
=\sum_{\nu=1}^Qw_\nu \phi(x_{j,\nu})v(x_{j,\nu}),
\qquad v\in P^k(I_j).
\]
\end{small}
By~\eqref{eq:quadrature}, $\Pi_h^Q$ has the best approximation property in the discrete $L^2$ sense.

We replace $\Pi_h$ by $\Pi_h^Q$ in the last equation of~\eqref{eq:dg} and in~\eqref{eq:milstein-correction}.
Taking $v=1$ in the definition of $\Pi_h^Q$ and using~\eqref{eq:preserve}, we obtain~\eqref{eq:mean} with $G_j^n$ and $H_j^n$ replaced by
\begin{small}
\[
G_j^{n,Q}:=\sum_{\nu=1}^Qw_\nu g(t_n,u_h^{n,*}(x_{j,\nu})),\quad
H_j^{n,Q}:=\sum_{\nu=1}^Qw_\nu
\partial_u g(t_n,u_h^{n,*}(x_{j,\nu}))
\bigl(\Pi_h^Q g(t_n,u_h^{n,*})\bigr)(x_{j,\nu}),
\]
\end{small}
respectively.
Since the quadrature nodes and weights are deterministic, it follows as before that $u_h^{n,*}$, $G_j^{n,Q}$ and $H_j^{n,Q}$ are $\F_{t_n}$-measurable.

The first three equations of~\eqref{eq:dg} remain unchanged, so that~\eqref{eq:rk-tvd} still holds.
It thus suffices to prove the two estimates in~\eqref{eq:noise} for $G_j^{n,Q}$ and $H_j^{n,Q}$.
By Assumption~\ref{ass:noise}, \eqref{eq:sign} and~\eqref{eq:quadrature}, we have
\begin{small}
\[
|G_{j+1}^{n,Q}-G_j^{n,Q}|
\le L_g\sum_{\nu=1}^Qw_\nu
|u_h^{n,*}(x_{j+1,\nu})-u_h^{n,*}(x_{j,\nu})|
=L_g|\Delta\overline u_j^{n,*}|.
\]
\end{small}
The equality follows from the ordering property of the limited polynomials and the exactness of the quadrature rule for polynomials of degree at most $k$.

As in the proof of the second inequality in~\eqref{eq:noise}, the Cauchy--Schwarz inequality, the best approximation property of $\Pi_h^Q$, and~\eqref{eq:cell-oscillation} give, for $i=j,j+1$,
\begin{small}
\[
\left|H_i^{n,Q}-\sum_{\nu=1}^Qw_\nu q(t_n,u_h^{n,*}(x_{i,\nu}))\right|
\le L_g\left(\sum_{\nu=1}^Qw_\nu
|g(t_n,u_h^{n,*}(x_{i,\nu}))-g(t_n,\overline u_i^{n,*})|^2
\right)^{1/2}
\le L_g^2|\Delta\overline u_j^{n,*}|.
\]
\end{small}
Applying the same argument as for $G_j^{n,Q}$ to the function $q(t,u)$ yields
\begin{small}
\[
\left|\sum_{\nu=1}^Qw_\nu
\bigl[q(t_n,u_h^{n,*}(x_{j+1,\nu}))-q(t_n,u_h^{n,*}(x_{j,\nu}))\bigr]\right|
\le L_q|\Delta\overline u_j^{n,*}|.
\]
\end{small}
Combining these estimates gives
\begin{small}
\[
|H_{j+1}^{n,Q}-H_j^{n,Q}|
\le(L_q+2L_g^2)|\Delta\overline u_j^{n,*}|.
\]
\end{small}
It follows as in Section~\ref{sec:mainproof} that the estimates in Theorem~\ref{thm:main} hold with the same constant $\beta$.

\subsection{Discussions on limitations and counterexamples}\label{sec:examples}

We conclude this section with three examples illustrating the scope and limitations of Theorem~\ref{thm:main}.
In particular, we examine whether the expected total variation is nonincreasing, whether the estimates of stochastic total variation extend to spatially dependent noise, and whether limiting the endpoint deviations alone is sufficient.

Throughout this subsection, we take $f=\widehat f=0$ and evaluate the spatial integrals exactly.
Since $L_h=0$ and the limiter used in each example leaves the corresponding initial approximation $u_h^0$ unchanged, the first three equations of~\eqref{eq:dg} give $u_h^{0,*}=u_h^0$.

\begin{enumerate}
\item[(a)] \textit{Failure of TVD in expectation.}
Let $g(u)=\sigma\sin(\pi u/2)$, where $\sigma\in\mathbb R\setminus\{0\}$.
Suppose that $u_h^0$ is deterministic and piecewise constant, with $\overline u_j^0\in\{-1,1\}$ for all $j$ and $\TV(\overline u^0)>0$.
Since $g(\pm1)=\pm\sigma$ and $\partial_u g(\pm1)=0$, we have $G_j^0=\sigma\overline u_j^0$ and $H_j^0=0$ for all $j$.
It follows from~\eqref{eq:mean} that
\begin{small}
\[
\overline u_j^1=(1+\sigma\Delta W_0)\overline u_j^0,
\qquad
\TV(\overline u^1)=|1+\sigma\Delta W_0|\TV(\overline u^0).
\]
\end{small}
Since $\mathbb P(1+\sigma\Delta W_0<0)>0$, we have
\begin{small}
\[
\E|1+\sigma\Delta W_0|
=1+2\E(-1-\sigma\Delta W_0)_+>1.
\]
\end{small}
Consequently, $\E\TV(\overline u^1)>\TV(\overline u^0)$.
Thus, the fully discrete DG scheme~\eqref{eq:dg} does not in general satisfy the TVD property in expectation.

\item[(b)] \textit{Spatial dependence of the noise coefficient.}
We now allow $g$ to depend explicitly on $x$ and take $g(x,u)=\sin x$ on $[0,2\pi]$.
Take $N=2$, with $I_1=[0,\pi]$ and $I_2=[\pi,2\pi]$, and let $u_h^0\equiv0$.
Then
\begin{small}
\[
G_1^0=\frac1\pi\int_0^\pi\sin x\dd x=\frac2\pi,
\qquad
G_2^0=-\frac2\pi.
\]
\end{small}
Since $\partial_u g(x,u)=0$, we also have $H_1^0=H_2^0=0$.
Although $\TV(\overline u^0)=0$, the first time step gives
\begin{small}
\[
\TV(\overline u^1)
=2|G_2^0-G_1^0|\,|\Delta W_0|
=\frac8\pi|\Delta W_0|>0
\quad\text{a.s.}
\]
\end{small}
Thus, spatial dependence of the noise coefficient may generate nonzero total variation from constant initial data.

\item[(c)] \textit{Necessity of controlling the higher-order remainder.}
Consider a limiter that applies minmod to the endpoint deviations but leaves the higher-order remainder unchanged.
Specifically, we set $\theta_i=1$ in~\eqref{eq:limiter} on every cell $I_i$, both in the initialization and at each stage of~\eqref{eq:dg}.
Let $k\ge3$, $N\ge2$, and $g(u)=1-\cos u$.
For a fixed cell $I_j$ and $A\in\mathbb R\setminus\{0\}$, take
\begin{small}
\[
u_0(x)=
\begin{cases}
\displaystyle
A\frac{2(x-x_j)}{\Delta x}
\left(1-\frac{4(x-x_j)^2}{(\Delta x)^2}\right),
&x\in I_j,\\[1mm]
0,&x\in I_i,\quad i\ne j.
\end{cases}
\]
\end{small}
Since $u_0\in V_h^k$, we have $\Pi_h u_0=u_0$.
All cell averages and endpoint deviations of $u_0$ vanish, so the limiter leaves $u_0$ unchanged.
Hence $u_h^{0,*}=u_h^0=u_0$.
However,
\begin{small}
\[
G_j^0=\frac1{\Delta x}\int_{I_j}
\bigl(1-\cos(u_h^0(x))\bigr)\dd x>0,
\qquad G_i^0=0\quad(i\ne j).
\]
\end{small}
The strict inequality holds because the integrand is nonnegative and not identically zero for $A\ne0$.
On each cell $I_i$, $u_h^0$ is odd about $x_i$, so that $g(u_h^0)$ is even and $\partial_u g(u_h^0)$ is odd about $x_i$.
Since the cellwise $L^2$ projection preserves evenness about the cell center, $\mathcal H_h^0$ in~\eqref{eq:milstein-correction} is odd about $x_i$ on $I_i$, and hence $H_i^0=0$.
The first time step therefore gives
\begin{small}
\[
\TV(\overline u^0)=0,\qquad
\TV(\overline u^1)=2G_j^0|\Delta W_0|,
\]
\end{small}
and
\begin{small}
\[
\E\TV(\overline u^1)
=2G_j^0\sqrt{\frac{2\Delta t}{\pi}}>0.
\]
\end{small}
This contradicts any estimate of the form $\E\TV(\overline u^1)\le C\TV(\overline u^0)$ with a finite constant $C$.
Thus, classical endpoint limiting alone is insufficient to establish the estimates in Theorem~\ref{thm:main} for general nonlinear multiplicative noise.

In contrast, applying the STV limiter to the same initial data gives $\theta_j=0$ by~\eqref{eq:theta}, since $B_j>0$ and $\Delta\overline u_{j-1}^0=\Delta\overline u_j^0=0$.
Thus, the higher-order remainder is removed before the first time step.
\end{enumerate}

\section{Numerical experiments}\label{sec:numerical}

We present numerical experiments for the DG scheme~\eqref{eq:dg}.
Unless otherwise specified, the CFL number is set to be $0.2$ for the $P^1$ case, $0.15$ for the $P^2$ case, and $0.1$ for the $P^3$ case.
Spatial integrals are evaluated using eight-point Gauss--Legendre quadrature.
Let $S$ denote the number of independent realizations. 
The same Brownian paths are used for different methods and meshes in each comparison.
For each realization $s=1,\ldots,S$, let $u_{h,s}$ and $u_{\mathrm{ref},s}$ denote the numerical and reference solutions at time $T$, respectively. 
Following~\cite[Section~4]{MR4048017}, we approximate the expected squared $L^2$ error by the Monte Carlo method
\begin{small}
\[
\E\left[\|u_h(T,\cdot)-u_{\mathrm{ref}}(T,\cdot)\|_{L^2(\mathcal I)}^2\right]
\approx e_2^2\pm\mathcal V,
\]
\end{small}
where $\mathcal I$ denotes the spatial interval of the corresponding example and
\begin{small}
\begin{equation}\label{eq:errors}
e_2=\left(\frac1S\sum_{s=1}^S z_s\right)^{1/2},
\qquad
\mathcal V=\frac{2}{\sqrt S}
\left(\frac1S\sum_{s=1}^S(z_s-e_2^2)^2\right)^{1/2},
\end{equation}
\end{small}
with $z_s=\|u_{h,s}-u_{\mathrm{ref},s}\|_{L^2(\mathcal I)}^2$.
Here, the quantity \(\mathcal V\) represents the Monte Carlo error.
For each realization, let $a_s$ and $b_s$ denote the minimum and maximum of the reference solution, respectively.
We define the upper and lower deviations from $[a_s,b_s]$ by
\begin{small}
\begin{equation*}
\delta_s^+=\left(\max_{x\in\mathcal I}u_{h,s}(x)-b_s\right)_+,
\qquad
\delta_s^-=\left(a_s-\min_{x\in\mathcal I}u_{h,s}(x)\right)_+.
\end{equation*}
\end{small}

\subsection{Stochastic Buckley--Leverett equation}\label{sec:bl}
We first consider the following stochastic Buckley--Leverett equation
\begin{small}
\begin{equation}\label{eq:bl}
\begin{cases}
\displaystyle \dd u+\partial_x\!\left(\frac{4u^2}{4u^2+(1-u)^2}\right)\dd t
=\displaystyle \frac{u(1-u)}{2(1+u^2)}\dd W_t,
& (\omega,t,x)\in\Omega\times(0,T]\times[-1,1],\\[2mm]
\displaystyle u(\omega,0,x)=\mathbf{1}_{[-1/2,0)}(x),
& (\omega,x)\in\Omega\times[-1,1].
\end{cases}
\end{equation}
\end{small}
This initial condition gives rise to a compound wave. 
The flux and initial condition are taken from the deterministic examples in~\cite[Example~3.5]{MR2126118} and~\cite[Example~4.3]{MR2994306}.
We consider the periodic interval $[-1,1]$, which is equivalent to $[0,\ell]$ with $\ell=2$ up to a spatial translation.

\begin{figure}[tb]\centering
\panel{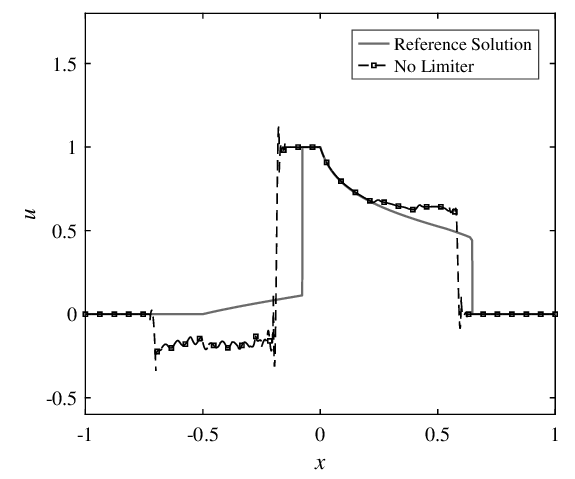}{No limiter, $N=80$.}\hfill\panel{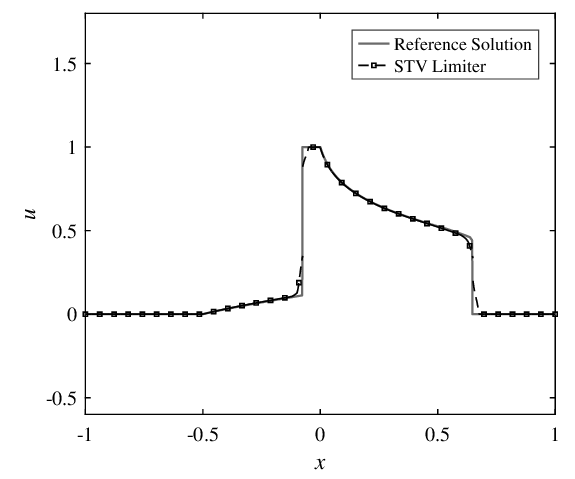}{STV limiter, $N=80$.}\\[3pt]
\panel{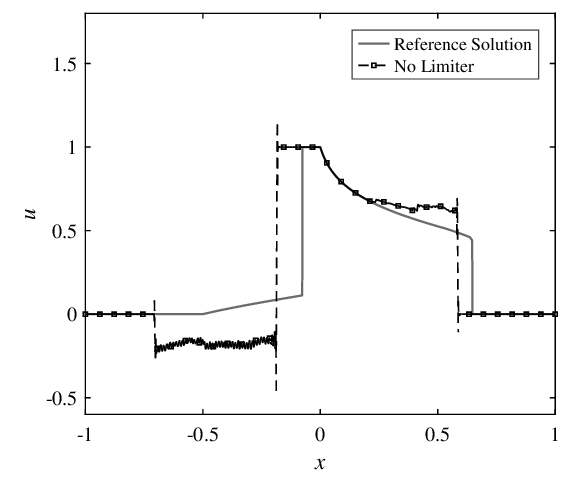}{No limiter, $N=320$.}\hfill\panel{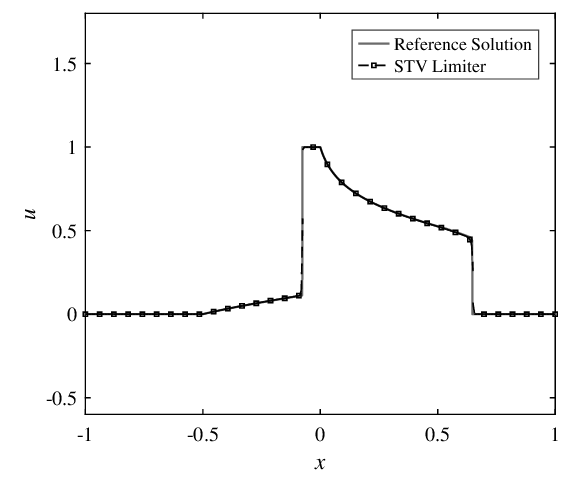}{STV limiter, $N=320$.}
\caption{Numerical solutions of the stochastic Buckley--Leverett equation~\eqref{eq:bl} with $T=0.4$, $k=3$, and $S=1$.}\label{fig:bl}
\end{figure}

We take $T=0.4$ and use the Godunov flux defined by
\begin{small}
\[
\widehat f(a,b)=
\begin{cases}
\displaystyle \min_{a\le v\le b}f(v), & a\le b,\\[2mm]
\displaystyle \max_{b\le v\le a}f(v), & a>b.
\end{cases}
\]
\end{small}
The reference solution is computed using a high-resolution finite volume method on $5120$ cells, with the third-order SSP Runge--Kutta method for the deterministic part and the Milstein scheme for the stochastic part.

Figure~\ref{fig:bl} shows that the DG solution without a limiter exhibits significant oscillations near the discontinuities, whereas the STV limiter effectively suppresses these oscillations. 
As the mesh is refined, the DG solution with the STV limiter provides a better approximation of the rarefaction wave and the shock.
For this realization, the $L^2$ error decreases from $0.04371$ at $N=80$ to $0.02802$ at $N=320$.

\begin{table}[tb]
\centering\small
\caption{$L^2$ errors and deviations for the stochastic Buckley--Leverett
equation~\eqref{eq:bl} with $T=0.4$, $k=3$, and $S=10^4$.}
\label{tab:bl-mesh}
\setlength{\tabcolsep}{5pt}
\begin{tabular}{ccccccc}
\toprule
& \multicolumn{4}{c}{$e_2$} & \multicolumn{2}{c}{$N=320$} \\
\cmidrule(lr){2-5}\cmidrule(lr){6-7}
Method & $N=40$ & $N=80$ & $N=160$ & $N=320$
       & $\max_{1\le s\le S}\delta_s^+$
       & $\max_{1\le s\le S}\delta_s^-$ \\
\midrule
No limiter & 3.52E-01 & 3.53E-01 & 3.54E-01 & 3.55E-01 & 1.88E-01 & 8.78E-01 \\
STV limiter & 7.17E-02 & 4.42E-02 & 3.56E-02 & 2.76E-02 & 5.55E-18 & 4.16E-18 \\
\bottomrule
\end{tabular}
\end{table}

Table~\ref{tab:bl-mesh} presents the $L^2$ errors for $S=10^4$ independent realizations.
On all four meshes, the STV limiter reduces the $L^2$ error for every realization.
In particular, for $N=320$, the error $e_2$ decreases from $0.3546$ without a limiter to $0.02764$ with the STV limiter.
On this mesh, the deviations beyond the reference range are reduced to the level of roundoff errors.

\subsection{Linear stochastic advection equation}\label{sec:linear}

We consider the following linear stochastic advection equation
\begin{small}
\begin{equation}\label{eq:num-linear}
\begin{cases}
\displaystyle \dd u+u_x\dd t=\frac12u\,\dd W_t,
& (\omega,t,x)\in\Omega\times(0,T]\times[0,2\pi],\\[2mm]
\displaystyle u(\omega,0,x)=u_0(x),
& (\omega,x)\in\Omega\times[0,2\pi].
\end{cases}
\end{equation}
\end{small}
The exact solution of~\eqref{eq:num-linear} is
\begin{small}
\[
u(\omega,t,x)
=u_0(x-t)\exp\!\left(\frac12W_t(\omega)-\frac18t\right).
\]
\end{small}
We use the upwind flux $\widehat f(a,b)=a$.

\begin{figure}[htb]\centering
\panel{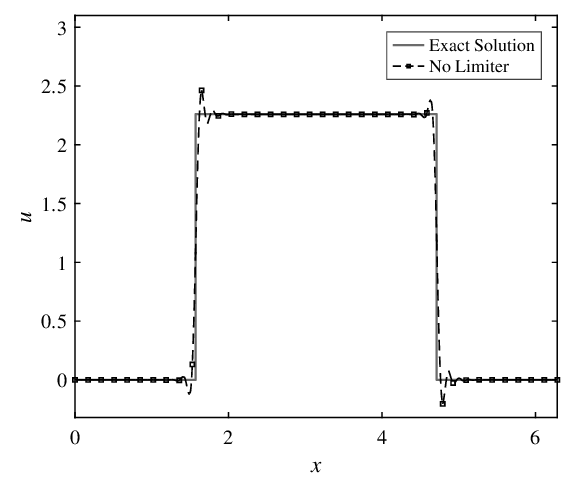}{No limiter, $N=80$.}\hfill
\panel{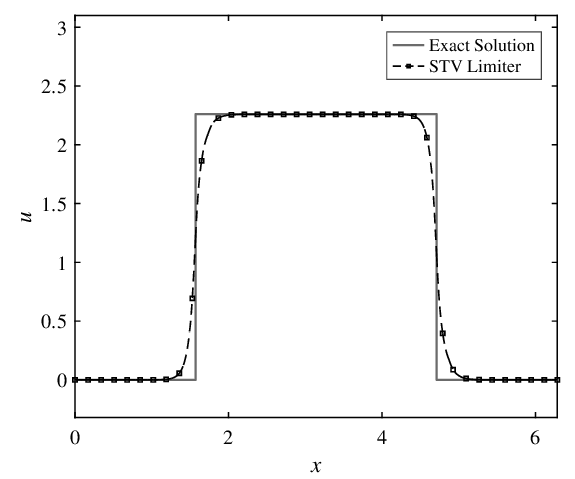}{STV limiter, $N=80$.}\\[3pt]
\panel{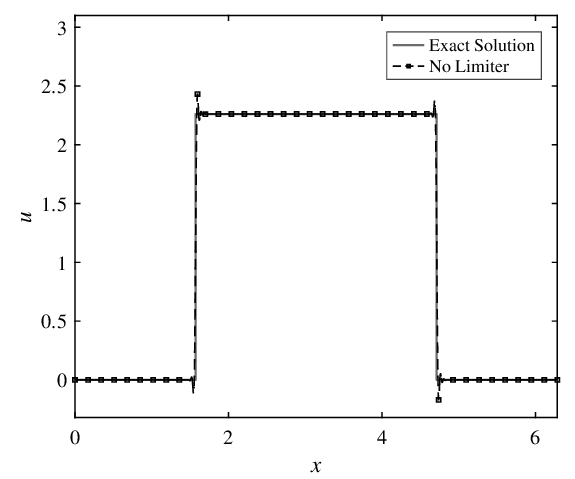}{No limiter, $N=320$.}\hfill
\panel{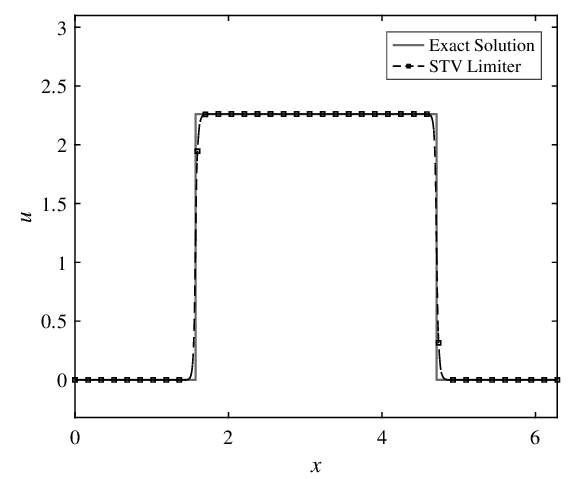}{STV limiter, $N=320$.}
\caption{Numerical solutions of~\eqref{eq:num-linear} with discontinuous initial data, $T=2\pi$, $k=3$, and $S=1$.}
\label{fig:square}
\end{figure}

We first consider the discontinuous initial condition $u_0(x)=\mathbf{1}_{[\pi/2,3\pi/2)}(x)$ and compute the solution at $T=2\pi$ with $k=3$.
This example was also considered in~\cite[Fig.~4.1]{MR4048017}, where the use of nonlinear limiters to control spurious oscillations was suggested in Remark~4.1.
As shown in Figure~\ref{fig:square}, the STV limiter effectively suppresses the spurious oscillations near both discontinuities.
For $N=320$, the STV limiter reduces $\delta_1^+$ from $0.1706$ to $7.84\times10^{-4}$ and $\delta_1^-$ from $0.1699$ to zero.

We next examine the local spatial accuracy of the STV limiter at $T=0.5$ for the smooth initial condition $u_0(x)=\sin x$ using $S=10^4$ independent realizations.
To distinguish the spatial error from the time discretization error, we introduce a time-discrete reference solution without spatial discretization.
Let $R(z)=1+z+z^2/2+z^3/6$ be the stability polynomial of the third-order SSP Runge--Kutta method and let $G_n=1+\Delta W_n/2+[(\Delta W_n)^2-\Delta t]/8$.
Applying the same time discretization as in~\eqref{eq:dg} to~\eqref{eq:num-linear} gives
\begin{small}
\[
u_\Delta^{n+1}(x)
=G_nR(-\Delta t\,\partial_x)u_\Delta^n(x),
\qquad u_\Delta^0(x)=\sin x.
\]
\end{small}
Since the derivatives of $\sin x$ and $\cos x$ remain in their linear span, the time-discrete solution can be expressed as
\begin{small}
\[
u_\Delta^n(x)=a^n\sin x+b^n\cos x.
\]
\end{small}
Substituting this expression into the above scheme and comparing the coefficients of $\sin x$ and $\cos x$, we obtain
\begin{small}
\begin{equation*}
a^{n+1}=G_n(Aa^n+Bb^n),
\qquad
b^{n+1}=G_n(Ab^n-Ba^n),
\end{equation*}
\end{small}
where $A=1-(\Delta t)^2/2$, $B=\Delta t-(\Delta t)^3/6$, $a^0=1$, and $b^0=0$.
This reference solution uses the same time discretization and Brownian increments as the DG scheme, but involves no spatial discretization.
In view of Proposition~\ref{prop:accuracy}, we evaluate the local $L^2$ error on
\(
D_T=\{x\in[0,2\pi]:|\cos(x-T)|\ge\sqrt2/2\},
\)
where the exact solution is strictly monotone on each connected component.
We define the local spatial error and its corresponding Monte Carlo error by
\begin{small}
\begin{equation*}
\begin{aligned}
e_2^s(D_T)
&=\left(\frac1S\sum_{r=1}^S z_r^s\right)^{1/2}, \qquad
\mathcal V^s(D_T)
=\frac{2}{\sqrt S}
\left(\frac1S\sum_{r=1}^S
\left(z_r^s-(e_2^s(D_T))^2\right)^2\right)^{1/2},
\end{aligned}
\end{equation*}
\end{small}
where
\(
z_r^s
=\|u_{h,r}(T,\cdot)-u_{\Delta,r}^M\|_{L^2(D_T)}^2,
\)
and $u_{\Delta,r}^M$ is the time-discrete reference solution corresponding to the same Brownian path.
The local space-time error $e_2(D_T)$ is defined as in~\eqref{eq:errors}, with the norm taken over $D_T$.

\begin{table}[tbp]
\centering\small
\caption{Spatial and space-time $L^2$ errors of the DG scheme with the STV limiter for~\eqref{eq:num-linear} with smooth initial data, $T=0.5$, and $S=10^4$.}
\label{tab:accuracy}
\begin{tabular}{ccccccc}
\toprule
& & \multicolumn{3}{c}{Local spatial error}
  & \multicolumn{2}{c}{Space-time error}\\
\cmidrule(lr){3-5}\cmidrule(lr){6-7}
$k$ & $N$ & $e_2^s(D_T)$ & Order & $\mathcal V^s(D_T)$
    & $e_2(D_T)$ & $e_2$\\
\midrule
1 & 40  & 1.22E-03 & --   & 2.38E-08 & 1.52E-03 & 8.55E-03\\
  & 80  & 3.02E-04 & 2.02 & 1.45E-09 & 5.38E-04 & 2.41E-03\\
  & 160 & 7.54E-05 & 2.00 & 9.05E-11 & 2.40E-04 & 7.84E-04\\
  & 320 & 1.88E-05 & 2.00 & 5.66E-12 & 1.16E-04 & 3.06E-04\\
  & 640 & 4.71E-06 & 2.00 & 3.53E-13 & 5.68E-05 & 1.38E-04\\
\addlinespace[.5ex]
2 & 40  & 3.82E-05 & --   & 2.32E-11 & 6.73E-04 & 1.75E-02\\
  & 80  & 4.02E-06 & 3.25 & 2.58E-13 & 3.37E-04 & 5.00E-03\\
  & 160 & 5.04E-07 & 3.00 & 4.04E-15 & 1.70E-04 & 1.46E-03\\
  & 320 & 6.29E-08 & 3.00 & 6.31E-17 & 8.49E-05 & 4.14E-04\\
  & 640 & 7.87E-09 & 3.00 & 9.86E-19 & 4.24E-05 & 1.37E-04\\
\addlinespace[.5ex]
3 & 40  & 1.02E-05 & --   & 1.66E-12 & 4.45E-04 & 8.63E-03\\
  & 80  & 2.04E-08 & 8.97 & 6.64E-18 & 2.28E-04 & 2.46E-03\\
  & 160 & 5.77E-10 & 5.15 & 5.30E-21 & 1.15E-04 & 7.07E-04\\
  & 320 & 3.58E-11 & 4.01 & 2.04E-23 & 5.66E-05 & 2.25E-04\\
  & 640 & 2.24E-12 & 4.00 & 7.98E-26 & 2.84E-05 & 8.39E-05\\
\bottomrule
\end{tabular}
\end{table}

Table~\ref{tab:accuracy} reports the local spatial errors and the local and global space-time errors.
We observe the expected order of accuracy $k+1$ for the local spatial error on the finest meshes.
For $k=3$ and $N=640$, the local spatial error is $2.24\times10^{-12}$, whereas the local space-time error is $2.84\times10^{-5}$.
The latter is dominated by the temporal discretization error.
These results demonstrate that the STV limiter preserves the expected high-order spatial accuracy in smooth, strictly monotone regions.

\subsection{Stochastic Burgers equation}\label{sec:burgers}

\begin{figure}[htb]\centering
\panel{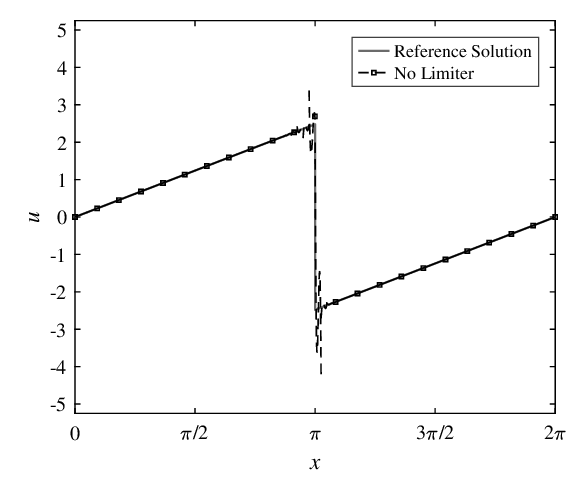}{No limiter, $N=80$.}\hfill
\panel{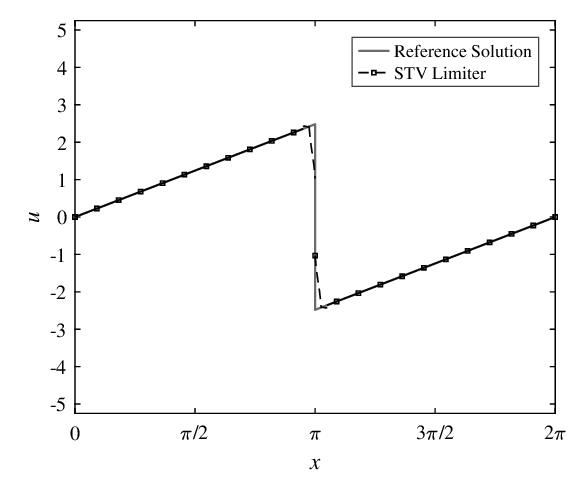}{STV limiter, $N=80$.}\\[3pt]
\panel{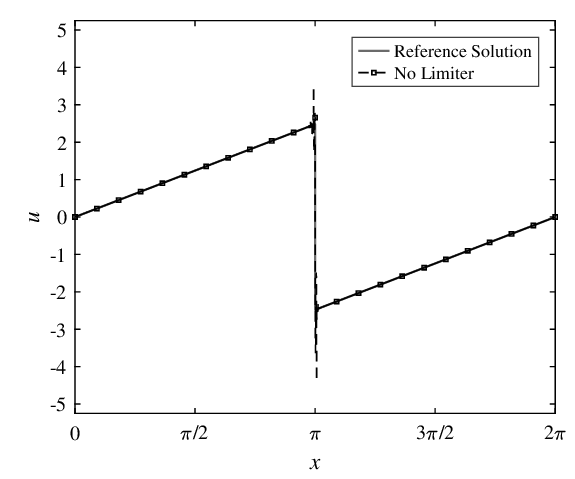}{No limiter, $N=320$.}\hfill
\panel{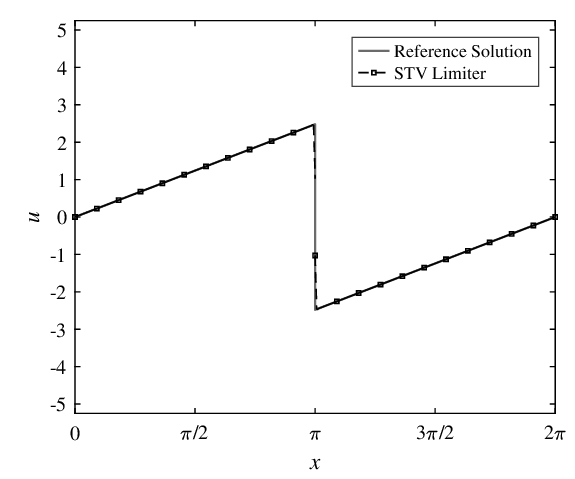}{STV limiter, $N=320$.}
\caption{Numerical solutions of the stochastic Burgers equation~\eqref{eq:num-burgers} with $T=3$, $k=3$, and $S=1$.}
\label{fig:burgers}
\end{figure}

We next consider the stochastic Burgers equation, which lies outside the scope of Theorem~\ref{thm:main} since its flux is not globally Lipschitz.
With multiplicative noise, the equation takes the form
\begin{small}
\begin{equation}\label{eq:num-burgers}
\begin{cases}
\displaystyle \dd u+\partial_x\!\left(\frac{u^2}{2}\right)\dd t
=\frac12u\,\dd W_t,
& (\omega,t,x)\in\Omega\times(0,T]\times[0,2\pi],\\[2mm]
\displaystyle u(\omega,0,x)=\sin x,
& (\omega,x)\in\Omega\times[0,2\pi].
\end{cases}
\end{equation}
\end{small}

Let $v(t,x)$ denote the entropy solution of the deterministic Burgers equation
\begin{small}
\begin{equation}\label{eq:burgers-det}
\begin{cases}
\displaystyle v_t+\partial_x\!\left(\frac{v^2}{2}\right)=0,
& (t,x)\in(0,\infty)\times[0,2\pi],\\[2mm]
\displaystyle v(0,x)=\sin x,
& x\in[0,2\pi].
\end{cases}
\end{equation}
\end{small}
The exact solution of~\eqref{eq:num-burgers} is given by
\begin{small}
\begin{equation}\label{eq:burgers-mult}
u(\omega,t,x)
=\exp\!\left(\frac12W_t(\omega)-\frac18t\right)
v(\tau(\omega,t),x),
\end{equation}
\end{small}
where $\tau(\omega,t)
=\int_0^t\exp\left(\frac12W_s(\omega)-\frac18s\right)\dd s.$
For the deterministic Burgers equation~\eqref{eq:burgers-det}, a shock first forms at $t=1$~\cite{MR1153252}.
For the stochastic equation~\eqref{eq:num-burgers}, a shock forms when $\tau(\omega,t)$ reaches one.
We take $T=3$ and $k=3$ and use the global Lax--Friedrichs flux
\begin{small}
\[
\widehat f(a,b)
=\frac14(a^2+b^2)-\frac{\alpha}{2}(b-a),
\qquad
\alpha=\max_j\|u_h\|_{L^\infty(I_j)}.
\]
\end{small}
Since the wave speed varies among realizations, we use a reference wave speed of $16$ to determine the time step.
We take $\Delta t=2^{-11}$ for $N=80$ and $\Delta t=2^{-13}$ for $N=320$, so that $16\Delta t/\Delta x\approx0.1$ on both meshes.
The reference solution is computed from~\eqref{eq:burgers-mult}, with the integral defining $\tau(\omega,t)$ evaluated numerically with time step $2^{-18}$.

\begin{table}[bp]
\centering\small
\caption{$L^2$ errors and deviations for the stochastic Burgers equation~\eqref{eq:num-burgers}
with $T=3$, $k=3$, $N=320$, and $S=10^4$.}
\label{tab:burgers-errors}
\begin{tabular}{ccccc}
\toprule
Method & $e_2$ & $\mathcal V$
    & $\max_{1\le s\le S}\delta_s^+$
    & $\max_{1\le s\le S}\delta_s^-$ \\
\midrule
No limiter  & 5.42E-02 & 9.66E-05 & 3.31E+00 & 3.51E+00 \\
STV limiter & 4.98E-02 & 7.31E-05 & $0$ & $0$ \\
\bottomrule
\end{tabular}
\end{table}

Figure~\ref{fig:burgers} shows that the STV limiter effectively suppresses the spurious oscillations near the shock on both meshes.
For this realization, a shock forms at approximately $t=0.8694$.
Table~\ref{tab:burgers-errors} reports the $L^2$ errors and deviations for $S=10^4$ independent realizations, of which $9878$ have developed a shock by $T=3$.
For $N=320$, the STV limiter reduces the error $e_2$ from $0.05417$ to $0.04983$, and both the upper and lower deviations vanish.

\subsection{Additional nonlinear fluxes}\label{sec:other-fluxes}

\begin{figure}[htb]\centering
\panel{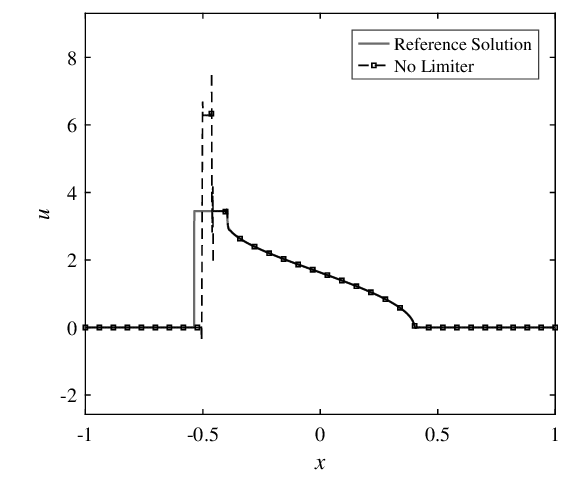}{$f(u)=\sin u$, no limiter.}\hfill
\panel{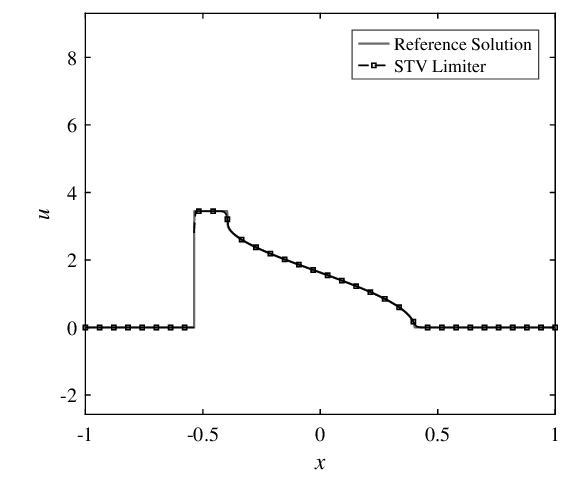}{$f(u)=\sin u$, STV limiter.}\\[3pt]
\panel{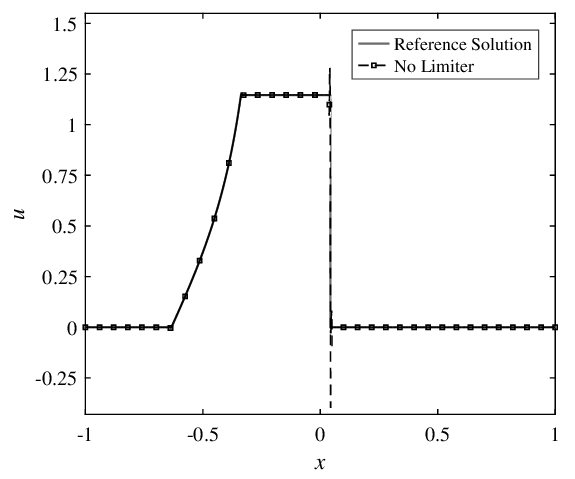}{$f(u)=\sqrt{1+u^2}-1-u/3$, no limiter.}\hfill
\panel{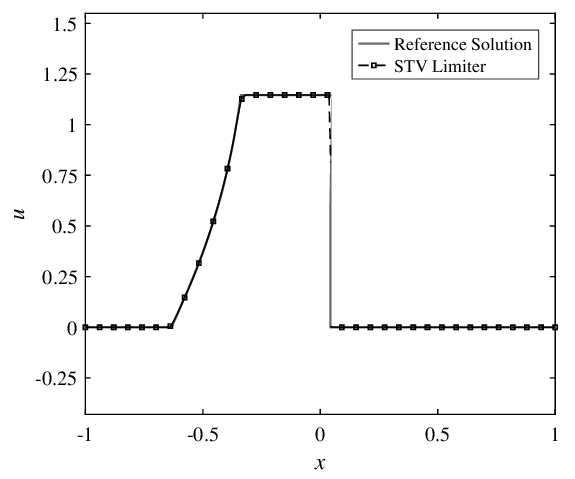}{$f(u)=\sqrt{1+u^2}-1-u/3$, STV limiter.}
\caption{Numerical solutions of~\eqref{eq:num-sine} and~\eqref{eq:num-sqrt} with $T=0.4$, $k=3$, $N=320$, and $S=1$.}
\label{fig:other-fluxes}
\end{figure}

We further consider two stochastic conservation laws with nonconvex and convex fluxes, respectively. 
The first problem is
\begin{small}
\begin{equation}\label{eq:num-sine}
\begin{cases}
\displaystyle \dd u+\partial_x(\sin u)\dd t=0.3\sin u\,\dd W_t,
& (\omega,t,x)\in\Omega\times(0,T]\times[-1,1],\\[2mm]
\displaystyle u(\omega,0,x)=3.5\,\mathbf{1}_{[-1/2,0)}(x),
& (\omega,x)\in\Omega\times[-1,1].
\end{cases}
\end{equation}
\end{small}
The second problem is
\begin{small}
\begin{equation}\label{eq:num-sqrt}
\begin{cases}
\displaystyle \dd u+\partial_x\!\left(\sqrt{1+u^2}-1-\frac{u}{3}\right)\dd t=0.3u\,\dd W_t,
& (\omega,t,x)\in\Omega\times(0,T]\times[-1,1],\\[2mm]
\displaystyle u(\omega,0,x)=\mathbf{1}_{[-1/2,0)}(x),
& (\omega,x)\in\Omega\times[-1,1].
\end{cases}
\end{equation}
\end{small}
We take $T=0.4$ and use the Godunov flux.
The reference solutions are computed by the finite volume method described in Section~\ref{sec:bl}.

Figure~\ref{fig:other-fluxes} illustrates the effectiveness of the STV limiter in controlling numerical oscillations for both convex and nonconvex fluxes.
The corresponding $L^2$ errors for $S=10^4$ independent realizations are reported in Table~\ref{tab:other-fluxes}.
For both fluxes, the STV limiter reduces $e_2$ on all four meshes.
For the sine flux, the $L^2$ error is smaller for every realization on each mesh.
In particular, for $N=320$, $e_2$ decreases from $0.8929$ to $0.08458$ for the sine flux and from $0.03210$ to $0.02383$ for the second flux.

\begin{table}[tbp]
\centering\small
\setlength{\tabcolsep}{2.75pt}
\caption{$L^2$ errors for~\eqref{eq:num-sine} and~\eqref{eq:num-sqrt}
with $T=0.4$, $k=3$, and $S=10^4$.}
\label{tab:other-fluxes}
\begin{tabular}{@{}*{9}{c}@{}}
\toprule
& \multicolumn{4}{c}{$f(u)=\sin u$}
& \multicolumn{4}{c}{$f(u)=\sqrt{1+u^2}-1-u/3$} \\
\cmidrule(lr){2-5}\cmidrule(lr){6-9}
Method & $N=40$ & $N=80$ & $N=160$ & $N=320$
       & $N=40$ & $N=80$ & $N=160$ & $N=320$ \\
\midrule
No limiter  & 8.27E-01 & 8.80E-01 & 8.45E-01 & 8.93E-01
            & 8.65E-02 & 6.43E-02 & 4.60E-02 & 3.21E-02 \\
STV limiter & 2.66E-01 & 1.87E-01 & 1.22E-01 & 8.46E-02
            & 7.36E-02 & 5.05E-02 & 3.49E-02 & 2.38E-02 \\
\bottomrule
\end{tabular}
\end{table}

\subsection{Higher-order limiting under nonlinear noise}\label{sec:interior}

Finally, to examine the effect of the higher-order remainder scaling under nonlinear noise, we consider the following stochastic transport equation
\begin{small}
\begin{equation}\label{eq:num-nonlinear-noise}
\begin{cases}
\displaystyle \dd u+u_x\dd t=g(u)\dd W_t,
& (\omega,t,x)\in\Omega\times(0,T]\times[0,2\pi],\\[2mm]
\displaystyle u(\omega,0,x)=\mathbf{1}_{[\pi/2,3\pi/2)}(x),
& (\omega,x)\in\Omega\times[0,2\pi].
\end{cases}
\end{equation}
\end{small}
Two nonlinear noise coefficients are tested: $g(u)=1-\cos u$ and $g(u)=\tanh u$.
We use the upwind flux $\widehat f(a,b)=a$ and take $T=0.5$.
The solution remains a square wave moving to the right at unit speed, with its height satisfying $\dd a=g(a)\dd W_t$ and $a(0)=1$.
The reference solution is constructed by approximating $a(t)$ using the Milstein method with a fine time step.

\begin{figure}[tb]\centering
\panel{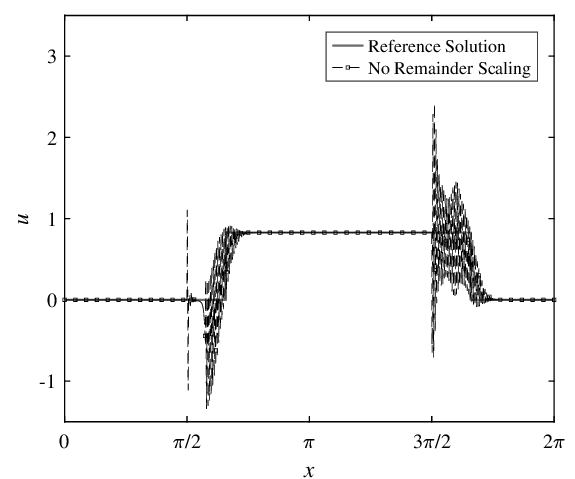}{$g(u)=1-\cos u$, no remainder scaling.}\hfill
\panel{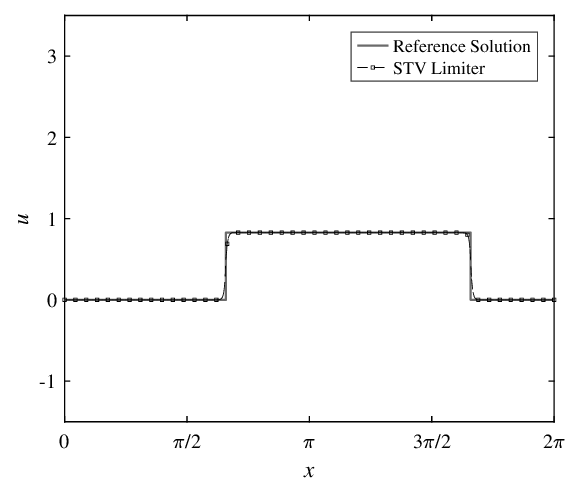}{$g(u)=1-\cos u$, STV limiter.}\\[3pt]
\panel{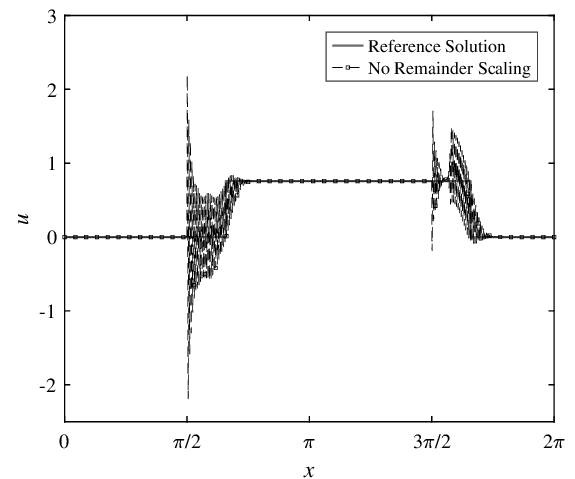}{$g(u)=\tanh u$, no remainder scaling.}\hfill
\panel{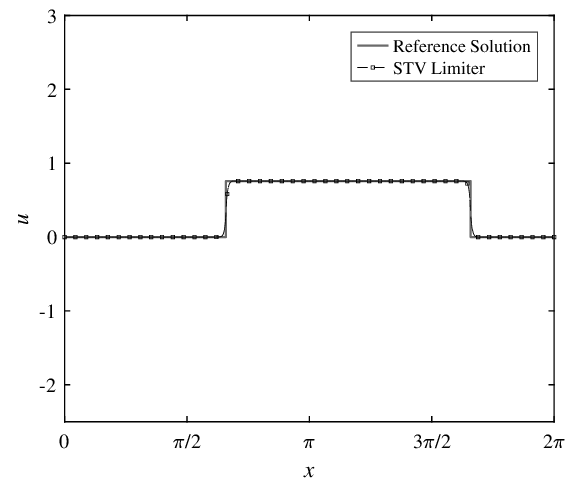}{$g(u)=\tanh u$, STV limiter.}
\caption{Numerical solutions of~\eqref{eq:num-nonlinear-noise} with $T=0.5$, $k=3$, $N=320$, and $S=1$.}\label{fig:interior}
\end{figure}

As demonstrated in Section~\ref{sec:examples}, limiting the endpoint deviations alone is insufficient to establish the estimates of stochastic total variation for general nonlinear noise coefficients.
We therefore compare the STV limiter with a variant without remainder scaling, obtained by setting $\theta_j=1$ in~\eqref{eq:limiter}.
For $k=1,2$, the remainder vanishes, and the two limiters coincide.
For $k\ge3$, the two limiters preserve the same cell averages and yield the same modified endpoint deviations for a given input polynomial, but may give different noise averages.

\begin{table}[b]
\centering\small
\setlength{\tabcolsep}{3pt}
\caption{$L^2$ errors for~\eqref{eq:num-nonlinear-noise}
with $T=0.5$, $k=3$, and $S=10^4$.}
\label{tab:interior}
\resizebox{\linewidth}{!}{%
\begin{tabular}{@{}*{9}{c}@{}}
\toprule
& \multicolumn{4}{c}{$g(u)=1-\cos u$}
& \multicolumn{4}{c}{$g(u)=\tanh u$}\\
\cmidrule(lr){2-5}\cmidrule(lr){6-9}
Method & $N=40$ & $N=80$ & $N=160$ & $N=320$
       & $N=40$ & $N=80$ & $N=160$ & $N=320$\\
\midrule
No remainder scaling
& 1.99E+00 & 1.53E+00 & 1.11E+00 & 7.93E-01
& 1.71E+00 & 1.38E+00 & 1.08E+00 & 8.35E-01\\
STV limiter
& 2.40E-01 & 1.82E-01 & 1.38E-01 & 1.04E-01
& 2.53E-01 & 1.92E-01 & 1.45E-01 & 1.10E-01\\
\bottomrule
\end{tabular}%
}
\end{table}

Figure~\ref{fig:interior} shows that limiting the endpoint deviations alone leaves substantial oscillations within cells.
These oscillations are effectively suppressed by scaling the higher-order remainder.
Table~\ref{tab:interior} reports the $L^2$ errors for $S=10^4$ independent realizations.
For both noise coefficients, the STV limiter gives a smaller $L^2$ error than its variant without remainder scaling on all four meshes.

\section{Concluding remarks}\label{sec:conclusion}

In this paper, we have extended the classical total variation estimates of Cockburn and Shu~\cite{MR983311} to stochastic conservation laws by developing the STV limiter for fully discrete DG methods.
Our analysis reveals the necessity of controlling the higher-order polynomial remainder in the presence of nonlinear multiplicative noise.
For any fixed polynomial degree $k\ge1$, we have shown that the exponentially weighted total variation of the cell averages is a nonnegative supermartingale under a suitable CFL condition.
We have also proved that the STV limiter preserves local high-order accuracy in smooth, strictly monotone regions.
Numerical experiments demonstrate the effectiveness of the STV limiter in suppressing spurious oscillations and illustrate the importance of scaling the higher-order remainder under nonlinear multiplicative noise.
Extensions to higher-order strong time discretizations for the stochastic part and the development of limiters that preserve high-order accuracy at smooth extrema constitute topics for future research.

\appendix

\section{Proof of Proposition~\ref{prop:accuracy}}\label{app:accuracy}

We first show that the minmod function leaves the endpoint deviations unchanged and then prove that the scaling factor $\theta_j$ is equal to one for sufficiently small $\Delta x$.

\begin{proof}
For $x\in I_{j-1}\cup I_j\cup I_{j+1}$, Taylor's formula gives
\begin{small}
\[
\left|u(x)-u(x_j)-u'(x_j)(x-x_j)\right|
\le\frac{M_u}{2}(x-x_j)^2.
\]
\end{small}
Combining this with~\eqref{eq:smoothassumptions}, we obtain
\begin{small}
\[
\begin{aligned}
\left|u_h(x)-u(x_j)-u'(x_j)(x-x_j)\right|
&\le |u_h(x)-u(x)|
+\left|u(x)-u(x_j)-u'(x_j)(x-x_j)\right|\\
&\le C_{\mathrm{app}}(\Delta x)^{k+1}
+\frac{M_u}{2}(x-x_j)^2.
\end{aligned}
\]
\end{small}
For $i=j-1,j,j+1$, we have
\begin{small}
\[
\begin{aligned}
\frac1{\Delta x}\int_{I_i}(x-x_j)\dd x
&=x_i-x_j=(i-j)\Delta x,\\
\frac1{\Delta x}\int_{I_i}(x-x_j)^2\dd x
&=(x_i-x_j)^2+\frac{(\Delta x)^2}{12}
=\left((i-j)^2+\frac1{12}\right)(\Delta x)^2.
\end{aligned}
\]
\end{small}
Consequently,
\begin{small}
\[
\begin{aligned}
\left|\overline u_i-u(x_j)-(i-j)\Delta x\,u'(x_j)\right|
&=\left|\frac1{\Delta x}\int_{I_i}
\bigl(u_h(x)-u(x_j)-u'(x_j)(x-x_j)\bigr)\dd x\right|\\
&\le C_{\mathrm{app}}(\Delta x)^{k+1}
+\frac{M_u}{2}\left((i-j)^2+\frac1{12}\right)(\Delta x)^2.
\end{aligned}
\]
\end{small}
In particular,
\begin{small}
\[
\begin{aligned}
|\overline u_j-u(x_j)|
&\le C_{\mathrm{app}}(\Delta x)^{k+1}
+\frac{M_u}{24}(\Delta x)^2,\\
|\overline u_{j-1}-u(x_j)+\Delta x\,u'(x_j)|
&\le C_{\mathrm{app}}(\Delta x)^{k+1}
+\frac{13M_u}{24}(\Delta x)^2,\\
|\overline u_{j+1}-u(x_j)-\Delta x\,u'(x_j)|
&\le C_{\mathrm{app}}(\Delta x)^{k+1}
+\frac{13M_u}{24}(\Delta x)^2.
\end{aligned}
\]
\end{small}
It follows that
\begin{small}
\[
\begin{aligned}
|\Delta\overline u_{j-1}-\Delta x\,u'(x_j)|
&=\left|[\overline u_j-u(x_j)]-[\overline u_{j-1}-u(x_j)+\Delta x\,u'(x_j)]\right|
\le 2C_{\mathrm{app}}(\Delta x)^{k+1}+\frac{7M_u}{12}(\Delta x)^2,\\
|\Delta\overline u_j-\Delta x\,u'(x_j)|
&=\left|[\overline u_{j+1}-u(x_j)-\Delta x\,u'(x_j)]-[\overline u_j-u(x_j)]\right|
\le 2C_{\mathrm{app}}(\Delta x)^{k+1}+\frac{7M_u}{12}(\Delta x)^2.
\end{aligned}
\]
\end{small}

Evaluating the Taylor estimate at $x=x_{j\pm\frac12}$ gives
\begin{small}
\[
\begin{aligned}
\left|u_{h,j+\frac12}^{-}-u(x_j)-\frac{\Delta x}{2}u'(x_j)\right|
&\le C_{\mathrm{app}}(\Delta x)^{k+1}
+\frac{M_u}{8}(\Delta x)^2,\\
\left|u_{h,j-\frac12}^{+}-u(x_j)+\frac{\Delta x}{2}u'(x_j)\right|
&\le C_{\mathrm{app}}(\Delta x)^{k+1}
+\frac{M_u}{8}(\Delta x)^2.
\end{aligned}
\]
\end{small}
By~\eqref{eq:offset} and the preceding estimates,
\begin{small}
\[
\begin{aligned}
\left|\widetilde u_j-\frac{\Delta x}{2}u'(x_j)\right|
&=\left|\left[u_{h,j+\frac12}^{-}-u(x_j)-\frac{\Delta x}{2}u'(x_j)\right]-[\overline u_j-u(x_j)]\right|
\le 2C_{\mathrm{app}}(\Delta x)^{k+1}+\frac{M_u}{6}(\Delta x)^2,\\
\left|\dbtilde u_j-\frac{\Delta x}{2}u'(x_j)\right|
&=\left|[\overline u_j-u(x_j)]-\left[u_{h,j-\frac12}^{+}-u(x_j)+\frac{\Delta x}{2}u'(x_j)\right]\right|
\le 2C_{\mathrm{app}}(\Delta x)^{k+1}+\frac{M_u}{6}(\Delta x)^2.
\end{aligned}
\]
\end{small}
Since $(\Delta x)^{k+1}\le(\Delta x)^2$ for $k\ge1$ and $0<\Delta x\le1$, the preceding estimates yield
\begin{small}
\begin{equation}\label{eq:tayloroffsets}
\begin{aligned}
\Delta\overline u_{j-1}
&=\Delta x\,u'(x_j)+O((\Delta x)^2),\quad&
\Delta\overline u_j
&=\Delta x\,u'(x_j)+O((\Delta x)^2),\\
\widetilde u_j
&=\frac{\Delta x}{2}u'(x_j)+O((\Delta x)^2),&
\dbtilde u_j
&=\frac{\Delta x}{2}u'(x_j)+O((\Delta x)^2).
\end{aligned}
\end{equation}
\end{small}
The constants in the $O((\Delta x)^2)$ terms depend only on $M_u$ and $C_{\mathrm{app}}$.
Since $|u'(x_j)|\ge c_0$, all four quantities in~\eqref{eq:tayloroffsets} have the sign of $u'(x_j)$ for small $\Delta x$, and
\begin{small}
\[
\max\{|\widetilde u_j|,|\dbtilde u_j|\}
<\min\{|\Delta\overline u_{j-1}|,|\Delta\overline u_j|\}.
\]
\end{small}
Thus, by~\eqref{eq:mm}, we have $\widetilde u_j^{(\mathrm{mod})}=\widetilde u_j$ and $\dbtilde u_j^{(\mathrm{mod})}=\dbtilde u_j$.
For $k=1,2$, we have $r_j\equiv0$, and hence~\eqref{eq:inactive} follows.

It remains to estimate $r_j$. Let $k\ge3$ and write
$\norm{v}_\infty:=\norm{v}_{L^\infty(I_j)}$.
All endpoint values below are taken from the polynomial on $I_j$.
By~\eqref{eq:offset}, we have $\widetilde u_j+\dbtilde u_j=u_h(x_{j+\frac12})-u_h(x_{j-\frac12})$ and $\widetilde u_j-\dbtilde u_j=u_h(x_{j+\frac12})+u_h(x_{j-\frac12})-2\overline u_j$.
Thus~\eqref{eq:r} gives
\begin{small}
\[
\compactmathspacing
u_h(x)
=\overline u_j
+\bigl[u_h(x_{j+\frac12})-u_h(x_{j-\frac12})\bigr]
\frac{x-x_j}{\Delta x}
+\bigl[u_h(x_{j+\frac12})+u_h(x_{j-\frac12})-2\overline u_j\bigr]
\left(\frac{3(x-x_j)^2}{(\Delta x)^2}-\frac14\right)+r_j(x).
\]
\end{small}
Define the quadratic Taylor polynomial $T_j$ and its cell average by
\begin{small}
\[
T_j(x)=u(x_j)+u'(x_j)(x-x_j)+\frac12u''(x_j)(x-x_j)^2,
\qquad
\overline T_j=\frac1{\Delta x}\int_{I_j}T_j(x)\dd x.
\]
\end{small}
Direct calculation gives
\begin{small}
\[
\begin{aligned}
&\overline T_j
=u(x_j)+\frac{(\Delta x)^2}{24}u''(x_j),\qquad T_j(x_{j+\frac12})-T_j(x_{j-\frac12})
=\Delta x\,u'(x_j),\\
&T_j(x_{j+\frac12})+T_j(x_{j-\frac12})-2\overline T_j
=\frac{(\Delta x)^2}{6}u''(x_j).
\end{aligned}
\]
\end{small}
Consequently,
\begin{small}
\[
T_j(x)=\overline T_j
+\bigl[T_j(x_{j+\frac12})-T_j(x_{j-\frac12})\bigr]\frac{x-x_j}{\Delta x}
+\bigl[T_j(x_{j+\frac12})+T_j(x_{j-\frac12})-2\overline T_j\bigr]
\left(\frac{3(x-x_j)^2}{(\Delta x)^2}-\frac14\right).
\]
\end{small}

Set $e(x):=u_h(x)-T_j(x)$ and $\overline e:=(1/\Delta x)\int_{I_j}e(x)\dd x=\overline u_j-\overline T_j$.
Subtracting the Taylor polynomial identity from the reconstruction formula gives
\begin{small}
\[
e(x)
=\overline e
+\bigl[e(x_{j+\frac12})-e(x_{j-\frac12})\bigr]
\frac{x-x_j}{\Delta x}
+\bigl[e(x_{j+\frac12})+e(x_{j-\frac12})-2\overline e\bigr]
\left(\frac{3(x-x_j)^2}{(\Delta x)^2}-\frac14\right)
+r_j(x).
\]
\end{small}
Hence $r_j$ can be expressed in terms of $e$ as
\begin{small}
\[
r_j(x)
=e(x)-\overline e
-\bigl[e(x_{j+\frac12})-e(x_{j-\frac12})\bigr]
\frac{x-x_j}{\Delta x}
-\bigl[e(x_{j+\frac12})+e(x_{j-\frac12})-2\overline e\bigr]
\left(\frac{3(x-x_j)^2}{(\Delta x)^2}-\frac14\right).
\]
\end{small}
Note that $|\overline e|\le\norm{e}_\infty$ and $|e(x_{j\pm\frac12})|\le\norm{e}_\infty$.
For $x\in I_j$, we have
\begin{small}
\[
\left|\frac{x-x_j}{\Delta x}\right|\le\frac12,\qquad
\left|\frac{3(x-x_j)^2}{(\Delta x)^2}-\frac14\right|\le\frac12.
\]
\end{small}
Therefore,
\begin{small}
\[
|r_j(x)|
\le |e(x)|+|\overline e|
+\frac12\bigl(|e(x_{j+\frac12})|+|e(x_{j-\frac12})|\bigr)+\frac12\bigl(|e(x_{j+\frac12})|+|e(x_{j-\frac12})|+2|\overline e|\bigr)\le5\norm{e}_\infty.
\]
\end{small}
Taking the supremum over $I_j$ yields
\begin{small}
\[
\norm{r_j}_\infty\le5\norm{e}_\infty=5\norm{u_h-T_j}_\infty.
\]
\end{small}

For $u_h-T_j$, Taylor's formula and~\eqref{eq:smoothassumptions} give
\begin{small}
\[
\begin{aligned}
|u(x)-T_j(x)|
&\le\frac{M_u}{6}|x-x_j|^3
\le\frac{M_u}{6}\left(\frac{\Delta x}{2}\right)^3
=\frac{M_u}{48}(\Delta x)^3,\qquad x\in I_j,\\
\norm{u_h-T_j}_\infty
&\le\norm{u_h-u}_\infty+\norm{u-T_j}_\infty
\le C_{\mathrm{app}}(\Delta x)^{k+1}
+\frac{M_u}{48}(\Delta x)^3.
\end{aligned}
\]
\end{small}
Combining these estimates, we obtain
\begin{small}
\begin{equation}\label{eq:residualaccuracy}
\norm{r_j}_\infty
\le5\norm{u_h-T_j}_\infty
\le5\left(C_{\mathrm{app}}(\Delta x)^{k+1}+\frac{M_u}{48}(\Delta x)^3\right).
\end{equation}
\end{small}
Since $r_j$ vanishes at both endpoints,
\begin{small}
\[
|r_j(x)|\le\left(\frac{\Delta x}{2}-|x-x_j|\right)
\norm{r_j'}_\infty.
\]
\end{small}
Also,
\begin{small}
\[
1-\frac{4(x-x_j)^2}{(\Delta x)^2}
=\frac4{(\Delta x)^2}
\left(\frac{\Delta x}{2}-|x-x_j|\right)
\left(\frac{\Delta x}{2}+|x-x_j|\right).
\]
\end{small}
Dividing in the cell interior and extending continuously to the endpoints gives $B_j\le(\Delta x/2)\norm{r_j'}_\infty$.
By the Markov inequality for polynomials, $\norm{p'}_\infty\le(2k^2/\Delta x)\norm{p}_\infty$ for any $p\in P^k(I_j)$.
Hence, by~\eqref{eq:residualaccuracy},
\begin{small}
\begin{equation}\label{eq:Baccuracy}
B_j\le k^2\norm{r_j}_\infty
\le5k^2\left(C_{\mathrm{app}}(\Delta x)^{k+1}+\frac{M_u}{48}(\Delta x)^3\right)
=O((\Delta x)^3).
\end{equation}
\end{small}
For sufficiently small $\Delta x$,~\eqref{eq:tayloroffsets} and~\eqref{eq:Baccuracy} imply
\begin{small}
\[
4B_j\le\frac{c_0}{2}\Delta x
\le\min\{|\Delta\overline u_{j-1}|,|\Delta\overline u_j|\}.
\]
\end{small}
Thus $\theta_j=1$ by~\eqref{eq:theta}, and~\eqref{eq:limiter} gives~\eqref{eq:inactive}.
\end{proof}

\section*{Acknowledgments}

The work of the first author was supported in part by the National Natural Science Foundation of China (Grant No.~12301566), the Science and Technology Commission of Shanghai Municipality (Grant No.~23JC1400300), and the Pujiang Program of Shanghai Magnolia Talent Plan (Grant No.~24PJD002).
The authors used OpenAI Codex to polish the English and to assist in writing and reviewing the numerical code.
The authors assume responsibility for all content.

\bibliographystyle{abbrv}
\bibliography{REF}

@techreport{reed1973triangular,
  author      = {Reed, William H. and Hill, Thomas R.},
  title       = {Triangular mesh methods for the neutron transport equation},
  institution = {Los Alamos Scientific Laboratory},
  address     = {Los Alamos, NM},
  number      = {LA-UR-73-479},
  year        = {1973}
}

@article {MR1010597,
    AUTHOR = {Cockburn, Bernardo and Hou, Suchung and Shu, Chi-Wang},
     TITLE = {The {R}unge-{K}utta local projection discontinuous {G}alerkin
              finite element method for conservation laws. {IV}. {T}he
              multidimensional case},
   JOURNAL = {Math. Comp.},
  FJOURNAL = {Mathematics of Computation},
    VOLUME = {54},
      YEAR = {1990},
    NUMBER = {190},
     PAGES = {545--581},
      ISSN = {0025-5718,1088-6842},
   MRCLASS = {65M60 (35L65 65N30)},
  MRNUMBER = {1010597},
       DOI = {10.2307/2008501},
       URL = {https://doi.org/10.2307/2008501},
}

@article {MR1015355,
    AUTHOR = {Cockburn, Bernardo and Lin, San Yih and Shu, Chi-Wang},
     TITLE = {{TVB} {R}unge-{K}utta local projection discontinuous
              {G}alerkin finite element method for conservation laws. {III}.
              {O}ne-dimensional systems},
   JOURNAL = {J. Comput. Phys.},
  FJOURNAL = {Journal of Computational Physics},
    VOLUME = {84},
      YEAR = {1989},
    NUMBER = {1},
     PAGES = {90--113},
      ISSN = {0021-9991,1090-2716},
   MRCLASS = {65M60 (35L65 65N30)},
  MRNUMBER = {1015355},
       DOI = {10.1016/0021-9991(89)90183-6},
       URL = {https://doi.org/10.1016/0021-9991(89)90183-6},
}

@article {MR1619652,
    AUTHOR = {Cockburn, Bernardo and Shu, Chi-Wang},
     TITLE = {The {R}unge-{K}utta discontinuous {G}alerkin method for
              conservation laws. {V}. {M}ultidimensional systems},
   JOURNAL = {J. Comput. Phys.},
  FJOURNAL = {Journal of Computational Physics},
    VOLUME = {141},
      YEAR = {1998},
    NUMBER = {2},
     PAGES = {199--224},
      ISSN = {0021-9991,1090-2716},
   MRCLASS = {65M60 (65L06 76M25)},
  MRNUMBER = {1619652},
       DOI = {10.1006/jcph.1998.5892},
       URL = {https://doi.org/10.1006/jcph.1998.5892},
}

@article {MR1103092,
    AUTHOR = {Cockburn, Bernardo and Shu, Chi-Wang},
     TITLE = {The {R}unge-{K}utta local projection
              {$P^1$}-discontinuous-{G}alerkin finite element method for
              scalar conservation laws},
   JOURNAL = {RAIRO Mod\'el. Math. Anal. Num\'er.},
  FJOURNAL = {RAIRO Mod\'elisation Math\'ematique et Analyse Num\'erique},
    VOLUME = {25},
      YEAR = {1991},
    NUMBER = {3},
     PAGES = {337--361},
      ISSN = {0764-583X},
   MRCLASS = {65M60},
  MRNUMBER = {1103092},
MRREVIEWER = {Shu\ Min\ Shen},
       DOI = {10.1051/m2an/1991250303371},
       URL = {https://doi.org/10.1051/m2an/1991250303371},
}

@article {MR983311,
    AUTHOR = {Cockburn, Bernardo and Shu, Chi-Wang},
     TITLE = {{TVB} {R}unge-{K}utta local projection discontinuous
              {G}alerkin finite element method for conservation laws. {II}.
              {G}eneral framework},
   JOURNAL = {Math. Comp.},
  FJOURNAL = {Mathematics of Computation},
    VOLUME = {52},
      YEAR = {1989},
    NUMBER = {186},
     PAGES = {411--435},
      ISSN = {0025-5718,1088-6842},
   MRCLASS = {65M60 (35L65 65N30)},
  MRNUMBER = {983311},
       DOI = {10.2307/2008474},
       URL = {https://doi.org/10.2307/2008474},
}

@article {MR1223232,
    AUTHOR = {Jiang, Guang Shan and Shu, Chi-Wang},
     TITLE = {On a cell entropy inequality for discontinuous {G}alerkin
              methods},
   JOURNAL = {Math. Comp.},
  FJOURNAL = {Mathematics of Computation},
    VOLUME = {62},
      YEAR = {1994},
    NUMBER = {206},
     PAGES = {531--538},
      ISSN = {0025-5718,1088-6842},
   MRCLASS = {65M60 (35L65 65M12)},
  MRNUMBER = {1223232},
MRREVIEWER = {G.\ Albinus},
       DOI = {10.2307/2153521},
       URL = {https://doi.org/10.2307/2153521},
}

@article {MR2084230,
    AUTHOR = {Zhang, Qiang and Shu, Chi-Wang},
     TITLE = {Error estimates to smooth solutions of {R}unge-{K}utta
              discontinuous {G}alerkin methods for scalar conservation laws},
   JOURNAL = {SIAM J. Numer. Anal.},
  FJOURNAL = {SIAM Journal on Numerical Analysis},
    VOLUME = {42},
      YEAR = {2004},
    NUMBER = {2},
     PAGES = {641--666},
      ISSN = {0036-1429,1095-7170},
   MRCLASS = {65M15 (65M60)},
  MRNUMBER = {2084230},
MRREVIEWER = {Carlos\ A.\ de Moura},
       DOI = {10.1137/S0036142902404182},
       URL = {https://doi.org/10.1137/S0036142902404182},
}

@incollection {MR2531713,
    AUTHOR = {Shu, Chi-Wang},
     TITLE = {Discontinuous {G}alerkin methods: general approach and
              stability},
 BOOKTITLE = {Numerical solutions of partial differential equations},
    SERIES = {Adv. Courses Math. CRM Barcelona},
     PAGES = {149--201},
 PUBLISHER = {Birkh\"auser, Basel},
      YEAR = {2009},
      ISBN = {978-3-7643-8939-0},
   MRCLASS = {65M60},
  MRNUMBER = {2531713},
}

@article {MR1873283,
    AUTHOR = {Cockburn, Bernardo and Shu, Chi-Wang},
     TITLE = {Runge-{K}utta discontinuous {G}alerkin methods for
              convection-dominated problems},
   JOURNAL = {J. Sci. Comput.},
  FJOURNAL = {Journal of Scientific Computing},
    VOLUME = {16},
      YEAR = {2001},
    NUMBER = {3},
     PAGES = {173--261},
      ISSN = {0885-7474,1573-7691},
   MRCLASS = {65M60 (65N30 76M25)},
  MRNUMBER = {1873283},
       DOI = {10.1023/A:1012873910884},
       URL = {https://doi.org/10.1023/A:1012873910884},
}

@article {MR3522970,
    AUTHOR = {Bauzet, C. and Charrier, J. and Gallou\"et, T.},
     TITLE = {Convergence of flux-splitting finite volume schemes for
              hyperbolic scalar conservation laws with a multiplicative
              stochastic perturbation},
   JOURNAL = {Math. Comp.},
  FJOURNAL = {Mathematics of Computation},
    VOLUME = {85},
      YEAR = {2016},
    NUMBER = {302},
     PAGES = {2777--2813},
      ISSN = {0025-5718,1088-6842},
   MRCLASS = {65M08 (35L60 35L65 35R60 60H15 65M12 65M75)},
  MRNUMBER = {3522970},
MRREVIEWER = {Nicolas\ Vauchelet},
       DOI = {10.1090/mcom/3084},
       URL = {https://doi.org/10.1090/mcom/3084},
}

@article {MR3475838,
    AUTHOR = {Bauzet, C. and Charrier, J. and Gallou\"et, T.},
     TITLE = {Convergence of monotone finite volume schemes for hyperbolic
              scalar conservation laws with multiplicative noise},
   JOURNAL = {Stoch. Partial Differ. Equ. Anal. Comput.},
  FJOURNAL = {Stochastic Partial Differential Equations. Analysis and
              Computations},
    VOLUME = {4},
      YEAR = {2016},
    NUMBER = {1},
     PAGES = {150--223},
      ISSN = {2194-0401,2194-041X},
   MRCLASS = {35L60 (35R60 60H15)},
  MRNUMBER = {3475838},
       DOI = {10.1007/s40072-015-0052-z},
       URL = {https://doi.org/10.1007/s40072-015-0052-z},
}

@article {MR4048017,
    AUTHOR = {Li, Yunzhang and Shu, Chi-Wang and Tang, Shanjian},
     TITLE = {A discontinuous {G}alerkin method for stochastic conservation
              laws},
   JOURNAL = {SIAM J. Sci. Comput.},
  FJOURNAL = {SIAM Journal on Scientific Computing},
    VOLUME = {42},
      YEAR = {2020},
    NUMBER = {1},
     PAGES = {A54--A86},
      ISSN = {1064-8275,1095-7197},
   MRCLASS = {65C30 (60H35)},
  MRNUMBER = {4048017},
MRREVIEWER = {Sa\'ul\ D\'iaz-Infante},
       DOI = {10.1137/19M125710X},
       URL = {https://doi.org/10.1137/19M125710X},
}

@article {MR890256,
    AUTHOR = {Shu, Chi-Wang},
     TITLE = {{TVB} uniformly high-order schemes for conservation laws},
   JOURNAL = {Math. Comp.},
  FJOURNAL = {Mathematics of Computation},
    VOLUME = {49},
      YEAR = {1987},
    NUMBER = {179},
     PAGES = {105--121},
      ISSN = {0025-5718,1088-6842},
   MRCLASS = {65M05 (35L65 65M10)},
  MRNUMBER = {890256},
MRREVIEWER = {M.\ K.\ Kadalbajoo},
       DOI = {10.2307/2008252},
       URL = {https://doi.org/10.2307/2008252},
}

@article {MR1273828,
    AUTHOR = {Biswas, Rupak and Devine, Karen D. and Flaherty, Joseph E.},
     TITLE = {Parallel, adaptive finite element methods for conservation
              laws},
 BOOKTITLE = {Proceedings of the {T}hird {ARO} {W}orkshop on {A}daptive
              {M}ethods for {P}artial {D}ifferential {E}quations ({T}roy,
              {NY}, 1992)},
   JOURNAL = {Appl. Numer. Math.},
  FJOURNAL = {Applied Numerical Mathematics. An IMACS Journal},
    VOLUME = {14},
      YEAR = {1994},
    NUMBER = {1--3},
     PAGES = {255--283},
      ISSN = {0168-9274,1873-5460},
   MRCLASS = {65M60 (65N30)},
  MRNUMBER = {1273828},
       DOI = {10.1016/0168-9274(94)90029-9},
       URL = {https://doi.org/10.1016/0168-9274(94)90029-9},
}

@article {MR2126118,
    AUTHOR = {Qiu, Jianxian and Shu, Chi-Wang},
     TITLE = {Runge-{K}utta discontinuous {G}alerkin method using {WENO}
              limiters},
   JOURNAL = {SIAM J. Sci. Comput.},
  FJOURNAL = {SIAM Journal on Scientific Computing},
    VOLUME = {26},
      YEAR = {2005},
    NUMBER = {3},
     PAGES = {907--929},
      ISSN = {1064-8275,1095-7197},
   MRCLASS = {65M06 (35L65 76M12)},
  MRNUMBER = {2126118},
       DOI = {10.1137/S1064827503425298},
       URL = {https://doi.org/10.1137/S1064827503425298},
}

@article {MR2022691,
    AUTHOR = {Qiu, Jianxian and Shu, Chi-Wang},
     TITLE = {Hermite {WENO} schemes and their application as limiters for
              {R}unge-{K}utta discontinuous {G}alerkin method:
              one-dimensional case},
   JOURNAL = {J. Comput. Phys.},
  FJOURNAL = {Journal of Computational Physics},
    VOLUME = {193},
      YEAR = {2004},
    NUMBER = {1},
     PAGES = {115--135},
      ISSN = {0021-9991,1090-2716},
   MRCLASS = {65M06 (35L65)},
  MRNUMBER = {2022691},
       DOI = {10.1016/j.jcp.2003.07.026},
       URL = {https://doi.org/10.1016/j.jcp.2003.07.026},
}

@article {MR2125442,
    AUTHOR = {Qiu, Jianxian and Shu, Chi-Wang},
     TITLE = {Hermite {WENO} schemes and their application as limiters for
              {R}unge-{K}utta discontinuous {G}alerkin method. {II}. {T}wo
              dimensional case},
   JOURNAL = {Comput. \& Fluids},
  FJOURNAL = {Computers \& Fluids. An International Journal},
    VOLUME = {34},
      YEAR = {2005},
    NUMBER = {6},
     PAGES = {642--663},
      ISSN = {0045-7930,1879-0747},
   MRCLASS = {65M06 (65M12)},
  MRNUMBER = {2125442},
       DOI = {10.1016/j.compfluid.2004.05.005},
       URL = {https://doi.org/10.1016/j.compfluid.2004.05.005},
}

@article {MR2199917,
    AUTHOR = {Qiu, Jianxian and Shu, Chi-Wang},
     TITLE = {A comparison of troubled-cell indicators for {R}unge-{K}utta
              discontinuous {G}alerkin methods using weighted essentially
              nonoscillatory limiters},
   JOURNAL = {SIAM J. Sci. Comput.},
  FJOURNAL = {SIAM Journal on Scientific Computing},
    VOLUME = {27},
      YEAR = {2005},
    NUMBER = {3},
     PAGES = {995--1013},
      ISSN = {1064-8275,1095-7197},
   MRCLASS = {65M60 (35L65)},
  MRNUMBER = {2199917},
MRREVIEWER = {Dennis\ C.\ Jespersen},
       DOI = {10.1137/04061372X},
       URL = {https://doi.org/10.1137/04061372X},
}

@article {MR2994306,
    AUTHOR = {Zhong, Xinghui and Shu, Chi-Wang},
     TITLE = {A simple weighted essentially nonoscillatory limiter for
              {R}unge-{K}utta discontinuous {G}alerkin methods},
   JOURNAL = {J. Comput. Phys.},
  FJOURNAL = {Journal of Computational Physics},
    VOLUME = {232},
      YEAR = {2013},
     PAGES = {397--415},
      ISSN = {0021-9991,1090-2716},
   MRCLASS = {65M60},
  MRNUMBER = {2994306},
       DOI = {10.1016/j.jcp.2012.08.028},
       URL = {https://doi.org/10.1016/j.jcp.2012.08.028},
}

@article {MR2601091,
    AUTHOR = {Zhang, Xiangxiong and Shu, Chi-Wang},
     TITLE = {On maximum-principle-satisfying high order schemes for scalar
              conservation laws},
   JOURNAL = {J. Comput. Phys.},
  FJOURNAL = {Journal of Computational Physics},
    VOLUME = {229},
      YEAR = {2010},
    NUMBER = {9},
     PAGES = {3091--3120},
      ISSN = {0021-9991,1090-2716},
   MRCLASS = {65M08 (35B50 35L65)},
  MRNUMBER = {2601091},
       DOI = {10.1016/j.jcp.2009.12.030},
       URL = {https://doi.org/10.1016/j.jcp.2009.12.030},
}

@article {MR2725380,
    AUTHOR = {Zhang, Xiangxiong and Shu, Chi-Wang},
     TITLE = {On positivity-preserving high order discontinuous {G}alerkin
              schemes for compressible {E}uler equations on rectangular
              meshes},
   JOURNAL = {J. Comput. Phys.},
  FJOURNAL = {Journal of Computational Physics},
    VOLUME = {229},
      YEAR = {2010},
    NUMBER = {23},
     PAGES = {8918--8934},
      ISSN = {0021-9991,1090-2716},
   MRCLASS = {76M10},
  MRNUMBER = {2725380},
       DOI = {10.1016/j.jcp.2010.08.016},
       URL = {https://doi.org/10.1016/j.jcp.2010.08.016},
}

@article {MR2886318,
    AUTHOR = {Zhang, Xiangxiong and Xia, Yinhua and Shu, Chi-Wang},
     TITLE = {Maximum-principle-satisfying and positivity-preserving high
              order discontinuous {G}alerkin schemes for conservation laws
              on triangular meshes},
   JOURNAL = {J. Sci. Comput.},
  FJOURNAL = {Journal of Scientific Computing},
    VOLUME = {50},
      YEAR = {2012},
    NUMBER = {1},
     PAGES = {29--62},
      ISSN = {0885-7474,1573-7691},
   MRCLASS = {65M60 (35L04 35L65 65M08 76M10 76M12)},
  MRNUMBER = {2886318},
MRREVIEWER = {Francesco\ Zirilli},
       DOI = {10.1007/s10915-011-9472-8},
       URL = {https://doi.org/10.1007/s10915-011-9472-8},
}

@book {MR1153252,
    AUTHOR = {LeVeque, Randall J.},
     TITLE = {Numerical methods for conservation laws},
    SERIES = {Lectures in Mathematics ETH Z\"urich},
   EDITION = {Second},
 PUBLISHER = {Birkh\"auser Verlag, Basel},
      YEAR = {1992},
     PAGES = {x+214},
      ISBN = {3-7643-2723-5},
   MRCLASS = {65Mxx (35L67 65-02 76L05 76Mxx 76N15)},
  MRNUMBER = {1153252},
       DOI = {10.1007/978-3-0348-8629-1},
       URL = {https://doi.org/10.1007/978-3-0348-8629-1},
}

@article {MR3066149,
    AUTHOR = {Zhu, Jun and Zhong, Xinghui and Shu, Chi-Wang and Qiu,
              Jianxian},
     TITLE = {Runge-{K}utta discontinuous {G}alerkin method using a new type
              of {WENO} limiters on unstructured meshes},
   JOURNAL = {J. Comput. Phys.},
  FJOURNAL = {Journal of Computational Physics},
    VOLUME = {248},
      YEAR = {2013},
     PAGES = {200--220},
      ISSN = {0021-9991,1090-2716},
   MRCLASS = {65M60},
  MRNUMBER = {3066149},
MRREVIEWER = {H.\ P.\ Dikshit},
       DOI = {10.1016/j.jcp.2013.04.012},
       URL = {https://doi.org/10.1016/j.jcp.2013.04.012},
}

@article {MR2050201,
    AUTHOR = {Mikulevicius, R. and Rozovskii, B. L.},
     TITLE = {Stochastic {N}avier-{S}tokes equations for turbulent flows},
   JOURNAL = {SIAM J. Math. Anal.},
  FJOURNAL = {SIAM Journal on Mathematical Analysis},
    VOLUME = {35},
      YEAR = {2004},
    NUMBER = {5},
     PAGES = {1250--1310},
      ISSN = {0036-1410,1095-7154},
   MRCLASS = {60H15 (35Q30 35R60 76D05 76F02 76M35)},
  MRNUMBER = {2050201},
MRREVIEWER = {Anna\ Karczewska},
       DOI = {10.1137/S0036141002409167},
       URL = {https://doi.org/10.1137/S0036141002409167},
}

@article {MR1722278,
    AUTHOR = {Capi\'nski, Marek and Cutland, Nigel J.},
     TITLE = {Stochastic {E}uler equations on the torus},
   JOURNAL = {Ann. Appl. Probab.},
  FJOURNAL = {The Annals of Applied Probability},
    VOLUME = {9},
      YEAR = {1999},
    NUMBER = {3},
     PAGES = {688--705},
      ISSN = {1050-5164,2168-8737},
   MRCLASS = {35R60 (03H05 35Q30 60H15 76B99 76M35)},
  MRNUMBER = {1722278},
       DOI = {10.1214/aoap/1029962809},
       URL = {https://doi.org/10.1214/aoap/1029962809},
}

@article {MR3161482,
    AUTHOR = {Glatt-Holtz, Nathan E. and Vicol, Vlad C.},
     TITLE = {Local and global existence of smooth solutions for the
              stochastic {E}uler equations with multiplicative noise},
   JOURNAL = {Ann. Probab.},
  FJOURNAL = {The Annals of Probability},
    VOLUME = {42},
      YEAR = {2014},
    NUMBER = {1},
     PAGES = {80--145},
      ISSN = {0091-1798,2168-894X},
   MRCLASS = {60H15 (35B65 35Q31 35R60 76B03)},
  MRNUMBER = {3161482},
MRREVIEWER = {Paul\ Andr\'e\ Razafimandimby},
       DOI = {10.1214/12-AOP773},
       URL = {https://doi.org/10.1214/12-AOP773},
}

@article {MR2419964,
    AUTHOR = {Feng, Jin and Nualart, David},
     TITLE = {Stochastic scalar conservation laws},
   JOURNAL = {J. Funct. Anal.},
  FJOURNAL = {Journal of Functional Analysis},
    VOLUME = {255},
      YEAR = {2008},
    NUMBER = {2},
     PAGES = {313--373},
      ISSN = {0022-1236,1096-0783},
   MRCLASS = {60H15 (35L65 35R60 60E15)},
  MRNUMBER = {2419964},
MRREVIEWER = {Isamu\ D\^oku},
       DOI = {10.1016/j.jfa.2008.02.004},
       URL = {https://doi.org/10.1016/j.jfa.2008.02.004},
}

@article {MR2652180,
    AUTHOR = {Debussche, A. and Vovelle, J.},
     TITLE = {Scalar conservation laws with stochastic forcing},
   JOURNAL = {J. Funct. Anal.},
  FJOURNAL = {Journal of Functional Analysis},
    VOLUME = {259},
      YEAR = {2010},
    NUMBER = {4},
     PAGES = {1014--1042},
      ISSN = {0022-1236,1096-0783},
   MRCLASS = {60H15 (35L65 35R60)},
  MRNUMBER = {2652180},
MRREVIEWER = {Marko\ Nedeljkov},
       DOI = {10.1016/j.jfa.2010.02.016},
       URL = {https://doi.org/10.1016/j.jfa.2010.02.016},
}

@article {MR3021756,
    AUTHOR = {Bauzet, Caroline and Vallet, Guy and Wittbold, Petra},
     TITLE = {The {C}auchy problem for conservation laws with a
              multiplicative stochastic perturbation},
   JOURNAL = {J. Hyperbolic Differ. Equ.},
  FJOURNAL = {Journal of Hyperbolic Differential Equations},
    VOLUME = {9},
      YEAR = {2012},
    NUMBER = {4},
     PAGES = {661--709},
      ISSN = {0219-8916,1793-6993},
   MRCLASS = {35R60 (35L60 60H15)},
  MRNUMBER = {3021756},
MRREVIEWER = {Alexander\ A.\ Pankov},
       DOI = {10.1142/S0219891612500221},
       URL = {https://doi.org/10.1142/S0219891612500221},
}

@article {MR2917120,
    AUTHOR = {Chen, Gui-Qiang and Ding, Qian and Karlsen, Kenneth H.},
     TITLE = {On nonlinear stochastic balance laws},
   JOURNAL = {Arch. Ration. Mech. Anal.},
  FJOURNAL = {Archive for Rational Mechanics and Analysis},
    VOLUME = {204},
      YEAR = {2012},
    NUMBER = {3},
     PAGES = {707--743},
      ISSN = {0003-9527,1432-0673},
   MRCLASS = {35R60 (35B25 35B30 35L45 35L60 60H15 76B03 76M35)},
  MRNUMBER = {2917120},
MRREVIEWER = {Marko\ Nedeljkov},
       DOI = {10.1007/s00205-011-0489-9},
       URL = {https://doi.org/10.1007/s00205-011-0489-9},
}

@article {MR3150169,
    AUTHOR = {Bauzet, Caroline and Vallet, Guy and Wittbold, Petra},
     TITLE = {The {D}irichlet problem for a conservation law with a
              multiplicative stochastic perturbation},
   JOURNAL = {J. Funct. Anal.},
  FJOURNAL = {Journal of Functional Analysis},
    VOLUME = {266},
      YEAR = {2014},
    NUMBER = {4},
     PAGES = {2503--2545},
      ISSN = {0022-1236,1096-0783},
   MRCLASS = {60H15 (35L65 35R60)},
  MRNUMBER = {3150169},
       DOI = {10.1016/j.jfa.2013.06.022},
       URL = {https://doi.org/10.1016/j.jfa.2013.06.022},
}

@article {MR2899255,
    AUTHOR = {Kr\"oker, I. and Rohde, C.},
     TITLE = {Finite volume schemes for hyperbolic balance laws with
              multiplicative noise},
   JOURNAL = {Appl. Numer. Math.},
  FJOURNAL = {Applied Numerical Mathematics. An IMACS Journal},
    VOLUME = {62},
      YEAR = {2012},
    NUMBER = {4},
     PAGES = {441--456},
      ISSN = {0168-9274,1873-5460},
   MRCLASS = {65M08 (35L65 35R60 60H15 60H35)},
  MRNUMBER = {2899255},
MRREVIEWER = {Yang\ Zhang},
       DOI = {10.1016/j.apnum.2011.01.011},
       URL = {https://doi.org/10.1016/j.apnum.2011.01.011},
}

@article {MR3601008,
    AUTHOR = {Bauzet, Caroline and Charrier, Julia and Gallou\"et, Thierry},
     TITLE = {Numerical approximation of stochastic conservation laws on
              bounded domains},
   JOURNAL = {ESAIM Math. Model. Numer. Anal.},
  FJOURNAL = {ESAIM. Mathematical Modelling and Numerical Analysis},
    VOLUME = {51},
      YEAR = {2017},
    NUMBER = {1},
     PAGES = {225--278},
      ISSN = {2822-7840,2804-7214},
   MRCLASS = {65M08 (35L60 35L65 35R60 60H15 65M12 65M75)},
  MRNUMBER = {3601008},
MRREVIEWER = {Nicolas\ Vauchelet},
       DOI = {10.1051/m2an/2016020},
       URL = {https://doi.org/10.1051/m2an/2016020},
}

@article {MR3207617,
    AUTHOR = {Bauzet, Caroline},
     TITLE = {On a time-splitting method for a scalar conservation law with
              a multiplicative stochastic perturbation and numerical
              experiments},
   JOURNAL = {J. Evol. Equ.},
  FJOURNAL = {Journal of Evolution Equations},
    VOLUME = {14},
      YEAR = {2014},
    NUMBER = {2},
     PAGES = {333--356},
      ISSN = {1424-3199,1424-3202},
   MRCLASS = {35R60 (35L60 35L65 35Q53 60H15)},
  MRNUMBER = {3207617},
MRREVIEWER = {Alexander\ A.\ Pankov},
       DOI = {10.1007/s00028-013-0215-1},
       URL = {https://doi.org/10.1007/s00028-013-0215-1},
}

@article {MR3800013,
    AUTHOR = {Karlsen, K. H. and Storr{\o}sten, E. B.},
     TITLE = {Analysis of a splitting method for stochastic balance laws},
   JOURNAL = {IMA J. Numer. Anal.},
  FJOURNAL = {IMA Journal of Numerical Analysis},
    VOLUME = {38},
      YEAR = {2018},
    NUMBER = {1},
     PAGES = {1--56},
      ISSN = {0272-4979,1464-3642},
   MRCLASS = {65M75 (35L60 35R60 60H07 60H15 65M15)},
  MRNUMBER = {3800013},
MRREVIEWER = {Latifa\ Debbi},
       DOI = {10.1093/imanum/drw075},
       URL = {https://doi.org/10.1093/imanum/drw075},
}

@article {MR2669400,
    AUTHOR = {Zhang, Qiang and Shu, Chi-Wang},
     TITLE = {Stability analysis and a priori error estimates of the third
              order explicit {R}unge-{K}utta discontinuous {G}alerkin method
              for scalar conservation laws},
   JOURNAL = {SIAM J. Numer. Anal.},
  FJOURNAL = {SIAM Journal on Numerical Analysis},
    VOLUME = {48},
      YEAR = {2010},
    NUMBER = {3},
     PAGES = {1038--1063},
      ISSN = {0036-1429,1095-7170},
   MRCLASS = {65M60 (35L65 65L06 65M12 65M20)},
  MRNUMBER = {2669400},
MRREVIEWER = {Georgios\ D.\ Akrivis},
       DOI = {10.1137/090771363},
       URL = {https://doi.org/10.1137/090771363},
}
\end{document}